\documentclass[11pt]{article}
\usepackage[T1]{fontenc}
\usepackage{lmodern,amsmath,amssymb,amsthm,mathtools,microtype,needspace}
\usepackage[a4paper,margin=27mm]{geometry}
\usepackage{xcolor}
\usepackage[colorlinks=true,linkcolor=blue!45!black,citecolor=blue!45!black,urlcolor=blue!45!black]{hyperref}
\hypersetup{pdftitle={Positive curvature quartics on Riemann surfaces: rigidity and complete realizations},pdfauthor={Xu Pang}}
\newtheorem{theorem}{Theorem}[section]
\newtheorem{proposition}[theorem]{Proposition}
\newtheorem{lemma}[theorem]{Lemma}
\newtheorem{corollary}[theorem]{Corollary}
\theoremstyle{definition}\newtheorem{example}[theorem]{Example}
\theoremstyle{remark}\newtheorem{remark}[theorem]{Remark}
\numberwithin{equation}{section}
\newcommand{\C}{\mathbb C}
\newcommand{\R}{\mathbb R}

\newcommand{\ii}{\sqrt{-1}}
\newcommand{\Deltac}{\Delta^{\C}}
\newcommand{\prooflead}[1]{\textbf{\upshape #1}\enspace\ignorespaces}
\allowdisplaybreaks[1]
\begin{document}
\title{\vspace{-1.35em}Positive curvature quartics on Riemann surfaces:\\rigidity and complete realizations}
\author{Xu Pang}
\date{}
\maketitle

\vspace{-1.65em}
\begin{abstract}
We study complete conformal metrics on noncompact Riemann surfaces
with prescribed positive curvature quartic $Q(X)=H|X|^4$, where $H$
is the Gaussian curvature. If one complete realization exists, there
is a continuum of them. Without assuming curvature decay, we prove
that the normalized total curvature $b$ defines a homeomorphism from
the space of complete realizations, with its $C^\infty_{\rm loc}$
topology, onto an interval $(0,B]\subset(0,1]$. The metrics decrease
strictly at every point as $b$ increases. All realizations
of $Q$ share the weighted line element $H^{1/4}ds$. We use the
associated distance to show that the intrinsic decay exponent $p$
in $H=r^{-p+o(1)}$ determines the metric whenever $p\ne4$. Here
$r$ denotes distance from a fixed point measured in the metric itself.
At $p=4$, one quartic admits a continuum of realizations with distinct
leading coefficients in $H\sim cr^{-4}$. For any prescribed $Q$ and
each fixed $\alpha\ne4$, the leading coefficient $c$ in
$H\sim cr^{-4}(\log r)^{-\alpha}$ determines the realization.
At $\alpha=4$, we construct a second quartic for which all
realizations of mass $0<b<1$ share the same leading term.
\end{abstract}

\begingroup
\par
\endgroup

\section{Introduction}

The classical prescribed curvature problem asks which functions arise as
the Gaussian curvature of a metric in a fixed conformal class. On a closed
surface of genus at least two, Berger~\cite[Theorem~1]{Berger71} showed
that every smooth strictly negative function can be prescribed, and
uniqueness follows from the maximum principle. In the conformal class
of the round sphere the Kazdan--Warner identity~\cite[Theorem~8.8]{KazdanWarner74}
excludes certain positive functions, while M\"obius pullbacks of the
round metric give nonuniqueness even for constant curvature.
On an open surface, complete conformal metrics with the same Gaussian
curvature may have different geometries at infinity. Hulin--Troyanov~\cite[\S\S0.1 and~0.3]{HulinTroyanov92} considered prescribing
asymptotic data at the ends along with the curvature. McOwen~\cite{McOwen85}
and Cheng--Lin~\cite{ChengLin99} studied prescribed Gaussian curvature
on the plane with positive total curvature.

A comparison theorem of Xiong--Yang--Yau~\cite[Corollary~1.10]{XYY}
suggests prescribing the value of the curvature tensor on tangent
vectors before normalizing them with respect to the unknown metric.
On a Riemann surface $M$ we view a conformal metric $q$ as a
Hermitian metric on $T^{1,0}M$ and put
\begin{equation}\label{eq:QH}
 Q_q(X)=R^q(X,\bar X,X,\bar X)=H_q(x)|X|_q^4,
 \qquad 0\ne X\in T_x^{1,0}M .
\end{equation}
In any complex dimension the first equality defines the
\emph{curvature quartic} $Q_q$ as the diagonal of the covariant Chern
curvature tensor $R^q$. Dividing by $|X|_q^4$ gives the holomorphic
sectional curvature $H_q(X)$. In complex dimension one every Hermitian
metric is K\"ahler and $H_q(X)$ is the Gaussian curvature $H_q(x)$.
We call $q$ a \emph{realization} of $Q$ if $Q_q=Q$. On a compact
complex manifold, the Xiong--Yang--Yau comparison theorem
gives $h\le cg$ whenever $H_g>0$ and $Q_h\le cQ_g$ for some $c>0$.
Thus a positive quartic has at most one Hermitian realization.

\Needspace{5\baselineskip}
On an open surface, a positive quartic may admit more than one complete realization.
In joint work~\cite[Example~4.7]{Companion},
we constructed two such realizations $g<h$ on $\C$ with $h/g\to\infty$ at infinity (see also Corollary~\ref{cor:full-window}).
Their Gaussian curvatures decay as different powers of the respective
intrinsic distances. It is therefore natural to ask whether the decay exponent suffices to distinguish complete realizations of a fixed positive quartic.

For a complete conformal metric $q$ of positive Gaussian curvature on a
connected noncompact Riemann surface $M$, fix $o\in M$ and write
$r_q(x)=d_q(o,x)$. We call
\begin{equation}\label{eq:actual-exponent}
 p_q=\lim_{x\to\infty}\frac{-\log H_q(x)}{\log(1+r_q(x))}
\end{equation}
the \emph{intrinsic decay exponent} of $q$ whenever the limit exists
and is finite. Here $x\to\infty$ means that $x$ leaves every compact subset of $M$.
The exponent is independent of $o$ and satisfies $p_q\ge2$ by
the second variation argument in Section~\ref{sec:parabolic}.

\begin{theorem}\label{thm:rigidity}
Let $g,h$ be complete conformal metrics with positive Gaussian curvature
on a noncompact Riemann surface. Suppose $p_g=p_h=p\ge2$ and $p\ne4$. Then, for
$0<\lambda\le\Lambda$,
\begin{equation}\label{eq:intro-comparison}
 \lambda Q_g\le Q_h\le\Lambda Q_g
 \quad\Longrightarrow\quad \lambda g\le h\le\Lambda g .
\end{equation}
In particular, $Q_g=Q_h$ implies $g=h$.
\end{theorem}

When the quartics are comparable, uniform equivalence of the metrics
preserves the intrinsic decay exponent whenever it exists
(Section~\ref{sec:weighted-distance}). Away from $p=4$,
Theorem~\ref{thm:rigidity} gives the converse with the comparison
constants of the compact case.

In earlier joint work~\cite[Proposition~4.8]{Companion} we compared
distances by integrating a length inequality along almost minimizing
curves. For power decay, that argument requires $p<4$.
Here the quartic itself determines a weighted distance.
On each complex tangent line $Q^{1/4}$ is a Hermitian norm,
so all realizations of $Q$ induce
the same metric $\widehat q=H_q^{1/2}q$ with line element
$H_q^{1/4}ds_q$. Comparable quartics give comparable weighted lengths
on every curve.

Along a minimizing ray from $o$, the weighted length between radii
$R$ and $2R$ is $R^{1-p/4+o(1)}$. For $p<4$ we measure the weighted
distance from $o$ to $x$. For $p>4$ the lengths are summable over
successive doublings of $R$. We then measure the weighted distance
from $x$ to infinity, taking the infimum over the same escaping curves
for both metrics. A distant point need not lie on a minimizing ray
from $o$, but nonnegative curvature allows us to join it to a nearby
ray while staying far from $o$. In both cases the estimates give
$\log r_h/\log r_g\to1$ and hence the sublogarithmic growth of
$\log(h/g)$ needed for the maximum principle.

For a fixed quartic, two finite exponents cannot lie on opposite
sides of four. If $2\le p_g<p_h<4$, then $g<h$ everywhere, whereas
$4<p_g<p_h$ gives $g>h$ everywhere
(Corollaries~\ref{cor:sides} and~\ref{cor:ordered-exponents}).
Every nondegenerate compact interval in $(2,4)$ or $(4,\infty)$
occurs as the range of exponents of a continuous family realizing one
quartic. The construction in Corollary~\ref{cor:full-window} uses the
asymptotic expansion of Chen, Ye and Zhou~\cite[Theorem~1.1]{ChenYeZhou20}.

To understand this reversal, consider the normalized total curvature,
or \emph{mass}, $b_q=(2\pi)^{-1}\int_M H_q\,dA_q$. By Cohn--Vossen
and Huber~\cite{CohnVossen35,Huber57}, a complete positively curved
noncompact Riemann surface is conformally $\C$ and $0<b_q\le1$
(see Lemma~\ref{lem:log-order}). Fix a plane coordinate $z$ for all
realizations and write $Q(z,\xi\partial_z)=P(z)|\xi|^4$, with $P$
smooth and strictly positive. By Shiohama's area growth formula and
the distance estimate of Li and Tam, the asymptotic area ratio
$A_q=1-b_q$ is also the limit of $\log r_q(z)/\log|z|$
(see \eqref{eq:area-ratio} and \eqref{eq:LiTam-distance}).
For fixed $Q$, \eqref{eq:mass-exponent-relation} shows that
$(4-p_q)A_q$ is independent of the realization whenever $p_q$ exists.
For two distinct noncritical exponents the product is nonzero
since at most one realization has mass one
(Corollary~\ref{cor:mass-identifies}). Thus $A_q$ increases with $p_q$
below four and decreases with it above four. In both cases the larger
metric has the larger area ratio.

\Needspace{6\baselineskip}
At $p_q=4$ the product vanishes for every area ratio. For
$P(z)=(1+|z|^2)^{-2}$, Theorem~\ref{thm:full-endpoint} gives a continuous
family of complete realizations $q_b$ of mass $b$ satisfying
\[
 H_{q_b}\sim\frac{4}{(1-b)^4}\,r_{q_b}^{-4},
 \qquad 0<b<1.
\]
The exponent is four throughout this family, but the leading
coefficient determines $b$. For a general fixed quartic, does the
coefficient $c_q$ in $H_q\sim c_qr_q^{-4}$ determine the metric?

For this decay the weighted length between radii $R$ and $2R$
along a minimizing ray tends to $c_q^{1/4}\log 2$.
More generally, let $f$ be positive and continuous on $[t_0,\infty)$.
For $H_q\sim c_qr_q^{-4}[f(\log r_q)]^4$, setting $t=\log r_q$ gives
the weighted line element $c_q^{1/4}f(t)\,dt$ to leading order along
the ray.

Write $J(t)$ for $\int_{t_0}^t f(v)\,dv$ if the integral diverges at
infinity and for $\int_t^\infty f(v)\,dv$ otherwise. The two choices
again correspond to distance from $o$ and distance to infinity.
In either case the weighted distance is asymptotic to
$c_q^{1/4}J(\log r_q)$ (Lemma~\ref{lem:critical-one-distance}).
When $f$ oscillates, the weighted cost of reaching a nearby ray
need not be negligible compared with the tail integral. To retain the
leading constant we construct escaping paths along which the radius increases
at speed arbitrarily close to one (Lemma~\ref{lem:outward-path}).
Recall that $J$ is regularly varying with index $\eta$ if
$J(at)/J(t)\to a^\eta$ for every $a>0$ as $t\to\infty$.

\begin{theorem}\label{thm:primitive-profile}
Let $g,h$ be complete conformal metrics of positive Gaussian curvature
on a noncompact Riemann surface $M$. Fix $o\in M$ and put
$r_q=d_q(o,\cdot)$ for $q=g,h$. Suppose that
$H_q\sim c_qr_q^{-4}[f(\log r_q)]^4$ at infinity with $c_q>0$ and
the same $f$ as above. If $J$ is regularly varying with index
$\eta\ne0$ and $\vartheta=Q_h/Q_g\to\kappa\in(0,\infty)$, then
\begin{equation}\label{eq:critical-radius-ratio}
 \frac{\log r_h}{\log r_g}\longrightarrow
 \ell=\left(\frac{\kappa c_g}{c_h}\right)^{1/(4\eta)} .
\end{equation}
If $c_h=\kappa c_g$, then $(\inf_M\vartheta)g\le h\le(\sup_M\vartheta)g$.
For arbitrary $c_g,c_h>0$, the additional hypothesis $\log f(t)=o(t)$
implies $\log(h/g)/\log r_g\to2(\ell-1)$.
\end{theorem}

\Needspace{8\baselineskip}
By Theorem~\ref{thm:primitive-profile}, the leading coefficient determines
the realization for fixed $Q$ and $f$ whenever $\eta\ne0$. In particular,
suppose two complete realizations $g,h$ of the same positive quartic satisfy
\[
 H_q\sim c_qr_q^{-4}(\log r_q)^{-\alpha},
 \qquad c_q>0,\quad q=g,h.
\]
For each fixed $\alpha\ne4$, equality $c_g=c_h$ forces $g=h$.
If $c_g<c_h$, then $g>h$ everywhere for $\alpha<4$ and $g<h$
everywhere for $\alpha>4$ (Corollary~\ref{cor:critical-leading}).

For the general comparison in Theorem~\ref{thm:primitive-profile},
combining \eqref{eq:critical-radius-ratio} with the Li--Tam estimate
\eqref{eq:LiTam-distance} gives $A_h=\ell A_g$.
Even when both area ratios vanish, \eqref{eq:critical-radius-ratio}
determines the limit of $\log r_h/\log r_g$.
In the logarithmic model $f(t)=t^{-\alpha/4}$ with $t_0>0$, we have
$4\eta=4-\alpha$. For fixed $P$ and $\alpha$, the expansion of
Chen, Ye and Zhou~\cite[Theorem~1.1]{ChenYeZhou20} shows that
$c_qA_q^{4-\alpha}$ is independent of the realization among those
with $A_q>0$ (Section~\ref{sec:leading-terms}).

\Needspace{7\baselineskip}
At $\alpha=4$ the area ratio drops out again. Now $J(t)=\log(t/t_0)$
satisfies $J(at)/J(t)\to1$ for every $a>0$. For
$P(z)=(1+|z|^2)^{-2}[\log(e+|z|^2)]^{-4}$,
Theorem~\ref{thm:full-endpoint} gives a continuous family of complete
realizations $q_b$ with the same leading term
\[
 H_{q_b}\sim\frac{1}{4r_{q_b}^4(\log r_{q_b})^4},
 \qquad 0<b<1.
\]
Their total curvatures $2\pi b$ run through $(0,2\pi)$ without repetition.

\Needspace{11\baselineskip}
For a general positive quartic, which total curvatures occur, and
how many complete realizations have each value? Lin~\cite[p.~292 and
Theorem~1.2]{Lin00} asked analogous questions for prescribed Gaussian
curvature on the plane. Here we fix the quartic and allow the Gaussian
curvature to vary. Let $\mathcal M(P)$ denote the space of complete
realizations of $P(z)|\xi|^4$ in our fixed coordinate, without
identifying metrics under coordinate changes.

\begin{theorem}\label{thm:realization}
Let $P$ be smooth and strictly positive on $\C$. If
$\mathcal M(P)\ne\varnothing$, there is a number $0<B_P\le1$ such that
\[
  \mathcal M(P)\longrightarrow (0,B_P],\qquad q\longmapsto b_q,
\]
is a homeomorphism for the $C^\infty_{\mathrm{loc}}$ topology on metrics.
The inverse $b\mapsto q_b$ is strictly decreasing at every point.
\end{theorem}

A single complete realization thus gives all smaller positive masses,
and the largest mass is attained by the smallest metric. Equivalently, the
area ratio parametrizes the family in increasing order by $[1-B_P,1)$.
Although $q_b\to q_{b_0}$ smoothly on compact sets as $b\to b_0$,
no two distinct members are uniformly equivalent. The proof uses
circular means and requires no pointwise expansion at infinity.

Coefficients comparable at infinity have the same mass interval
(Corollary~\ref{cor:coefficient-endpoints}). To estimate its endpoint
$B_P$, we return to the classical prescribed curvature problem.
Indeed, prescribing the quartic $P(z)|\xi|^4$ of $q=2e^{-2U}|dz|^2$
prescribes the Gaussian curvature $K=-2P$ of the auxiliary metric
$e^{2U}|dz|^2$, whose total curvature is $-2\pi b_q$
(Section~\ref{sec:power-coefficient}). Under power decay assumptions
on $K$, W.-M. Ni~\cite{WeiMingNi82} constructed solutions of logarithmic
growth. Cheng and Ni~\cite{ChengNi91,ChengNiII91} studied the ordering
of such solutions and introduced the integrability index
$a=\alpha_1(K)$, the supremum of those $s$ for which
$|K(z)|(1+|z|^2)^s$ is integrable on $\C$. Without a pointwise growth
bound on $K$, Cheng and Lin~\cite[Theorems~1.1 and~1.3]{ChengLin00}
obtained complete auxiliary metrics of total curvature $-2\pi b$ for
every finite $0<b\le a$. By \eqref{eq:reciprocal-completeness} this
gives $B_P=1$ if $a\ge1$ and $a\le B_P\le1$ if $0<a<1$.

Both bounds are attained for each prescribed index $a=\tau\in(0,1)$.
The radial coefficient $(1+|z|^2)^{-1-\tau}$ has mass interval
$(0,\tau]$ (Proposition~\ref{prop:power-coefficient}). Concentrating
part of the curvature measure on shrinking disks gives a coefficient
with mass interval $(0,1]$ (Proposition~\ref{prop:spike-endpoint}).
Every complete realization in this latter family has unbounded
curvature and no finite intrinsic decay exponent. Spreading the peaks
over a fixed arc reduces the mass interval to $(0,\tau]$ while
preserving the arithmetic and geometric means of $P$ on every circle
centered at the origin (Proposition~\ref{prop:two-means}).

Sections~\ref{sec:parabolic} and~\ref{sec:weighted-distance} establish
Theorem~\ref{thm:rigidity}. In Section~\ref{sec:critical-profile} we
prove Theorem~\ref{thm:primitive-profile}, using the mass comparison
of Section~\ref{sec:mass-comparison} for the sharp metric bounds.
Section~\ref{sec:mass-interval} gives the proof of
Theorem~\ref{thm:realization}, and Section~\ref{sec:classical} studies
the endpoint $B_P$. Appendix~\ref{app:radial-models} contains the
radial families and further examples of intrinsic decay.

\section{The curvature equation and comparison on surfaces}\label{sec:parabolic}

All surfaces are connected and without boundary. For positive functions
$F$ and $G$, we write $F\sim G$ if $F/G\to1$ and $F\asymp G$ if
$C^{-1}G\le F\le CG$ for some constant $C\ge1$.

We first record the normalization relating the curvature quartic to the
real metric. Let $q$ be a Hermitian metric on $T^{1,0}M$, where $(M,J)$ is a
complex manifold. The complex linear
identification of $(TM,J)$ with $T^{1,0}M$ sends $X$ to
$X^{1,0}=(X-\ii JX)/2$. The associated Riemannian metric is
\[
 q_{\R}(X,Y)=2\operatorname{Re}\langle X^{1,0},Y^{1,0}\rangle_q .
\]
We write $q$ for both metrics. Lengths, distances, gradients, and the
Laplacian $\Delta_q=\operatorname{div}_q\nabla_q$ refer to the real
metric. For these conventions see
\cite[(2.11)--(2.13), (4.7)--(4.8)]{Ballmann06}.

The curvature quartic is the diagonal of the covariant Chern curvature
tensor. For $0\ne X\in T_x^{1,0}M$,
\begin{equation}\label{eq:section-QH}
 Q_q(X)=R^q(X,\bar X,X,\bar X)=H_q(X)|X|_q^4,
\end{equation}
where $H_q(X)$ is the holomorphic sectional curvature. On a Riemann
surface, a positive quartic $Q$ is smooth, positive off the zero section,
and satisfies $Q(\xi X)=|\xi|^4Q(X)$ on each complex tangent line. Thus
its comparison on a tangent line is independent of the chosen nonzero
vector.

On a Riemann surface, take a holomorphic coordinate $z=x+\ii y$ and
write $a=|\partial_z|_q^2$. The identity $(\partial_x)^{1,0}=\partial_z$
gives $ds_q^2=2a(dx^2+dy^2)$ and $dA_q=2a\,dx\,dy$.
Conversely, a conformal metric $ds^2=\lambda|dz|^2$ determines
the Hermitian coefficient $a=\lambda/2$.
In complex dimension one the fundamental form is closed for degree
reasons. Thus $q$ is K\"ahler, and its holomorphic sectional curvature
$H_q$ is the Gaussian curvature $K_q$ of the real tangent plane
\cite[(4.50)]{Ballmann06}. In this coordinate,
\begin{equation}\label{eq:conventions}
 R^q_{z\bar z z\bar z}=-a\,\partial_z\partial_{\bar z}\log a,
 \qquad H_q=-a^{-1}\partial_z\partial_{\bar z}\log a=K_q .
\end{equation}
The Laplacians satisfy $\Delta_q=(2a)^{-1}(\partial_x^2+\partial_y^2)
=2\Deltac_q$, where $\Deltac_q=a^{-1}\partial_z\partial_{\bar z}$.

The index form along a minimizing ray gives the lower bound $p_q\ge2$
in \eqref{eq:actual-exponent}. Indeed, on a complete noncompact surface
of positive curvature, a lower bound
$H_q\ge c(1+r_q)^{-s}$ at infinity with $c>0$ and $0<s<2$ is
impossible. Take a unit-speed minimizing ray $\gamma$ from $o$ and
a parallel unit normal along it. For a fixed nonzero $\psi\in C_c^\infty((1,2))$, put
$\psi_R(t)=\psi(t/R)$. Nonnegativity of the index form in the normal
direction gives
\[
 \int_R^{2R}H_q(\gamma(t))\psi_R(t)^2\,dt
 \le \int_R^{2R}|\psi_R'(t)|^2\,dt .
\]
The left side is bounded below by a positive multiple of $R^{1-s}$ because
$r_q(\gamma(t))=t$, while the right side is $R^{-1}\int_1^2|\psi'|^2$.
This would bound $R^{2-s}$ as $R\to\infty$, contradicting $s<2$.
If the finite exponent $p_q$ in \eqref{eq:actual-exponent} were less
than two, any $s$ with $\max\{0,p_q\}<s<2$ would give precisely such a
lower bound. This proves $p_q\ge2$.

Now let $g,h$ be conformal metrics on the same Riemann surface.
Their coefficients transform in the same way under holomorphic
coordinate changes. Thus $u=\log(h_{z\bar z}/g_{z\bar z})$ is a
globally defined smooth function and $h=e^ug$. Applying
\eqref{eq:conventions} to $h_{z\bar z}=e^ug_{z\bar z}$ gives
$\Deltac_g u=H_g-e^u H_h$. This is the usual conformal change of
Gaussian curvature (cf.\ \cite[\S4.1, (4.2)]{HulinTroyanov92},
with the opposite sign for the real Laplacian).
By \eqref{eq:QH}, $Q_h(v)=e^{2u}H_h|v|_g^4$ on each tangent line.
Thus wherever $H_g>0$, the quotient
$\vartheta=Q_h(v)/Q_g(v)=e^{2u}H_h/H_g$ is independent of $v\ne0$, and
\begin{equation}\label{eq:scalar-comparison}
 \Deltac_g u=H_g(1-\vartheta e^{-u}).
\end{equation}
If $Q_h=Q_g$, the identity $e^{2u}H_h=H_g$ requires no division. Hence
\begin{equation}\label{eq:scalar}
 \Deltac_g u=H_g(1-e^{-u})
\end{equation}
holds even at zeros of the curvature.

The bounds $\lambda g\le h\le\Lambda g$ amount to the vanishing of
$(u-\log\Lambda)_+$ and $(\log\lambda-u)_+$, where $t_+=\max\{t,0\}$.
Equation~\eqref{eq:scalar-comparison} supplies the sign needed for
subharmonicity on each positivity set. To force the two positive
parts to vanish we also need control of their growth at infinity.

\begin{lemma}[Sublogarithmic growth]\label{lem:sublog}
Let $(M,g)$ be a complete noncompact connected Riemannian surface of
nonnegative Gaussian curvature, and put $r=d_g(o,\cdot)$. If $v$ is
locally Lipschitz and weakly subharmonic and
\[
 \limsup_{r(x)\to\infty}\frac{v(x)}{\log(1+r(x))}\le 0 ,
\]
then $v$ is constant.
\end{lemma}
\begin{proof}
On an oriented surface subharmonicity coincides with
plurisubharmonicity. When the limsup is zero, the claim then follows
from Ni--Tam \cite[Theorem~3.2]{NiTam03}. The distance argument below
also applies without an orientation. Distributional
Laplacian comparison gives $\Delta_g r\le 1/r$ away from $o$,
including across the cut locus \cite[Corollaries~2.11--2.12]{MMU}.
Since $|\nabla_g r|_g=1$ almost everywhere, $\Delta_g\log r\le0$ there. Fix $R_0>1$ and let
$A=\max_{\overline B_g(o,R_0)} v$. For $\delta>0$ the function
$w=v-A-\delta\log(r/R_0)$ is weakly subharmonic on $\{r>R_0\}$.
For each $\eta>0$, $(w-\eta)_+$ vanishes near $r=R_0$ by continuity
and compactness of the inner sphere, and at infinity by the growth
assumption. Testing with this compactly
supported function gives $\int|\nabla(w-\eta)_+|_g^2\,dA_g=0$,
hence $w\le\eta$. Letting first $\eta$ and then $\delta$ tend to
zero yields $v\le A$. Thus $v$ attains its maximum and is constant.
\end{proof}

\begin{lemma}\label{lem:truncations}
Let $g,h=e^u g$ be conformal metrics on a Riemann surface with $H_g>0$.
If $Q_h\le\Lambda Q_g$ for $\Lambda>0$, then $(u-\log\Lambda)_+$
is weakly subharmonic for $g$. If $Q_h\ge\lambda Q_g$ for $\lambda>0$,
then $(\log\lambda-u)_+$ is weakly subharmonic for $g$.
In each case, if the indicated function is constant, its value is zero.
\end{lemma}
\begin{proof}
In the upper-bound case put $f=u-\log\Lambda$, and in the lower-bound
case put $f=\log\lambda-u$. In either case \eqref{eq:scalar-comparison}
gives $\Delta_g f>0$ on $\{f>0\}$. Approximate $t_+$ locally
uniformly by smooth convex functions $\phi_\varepsilon$ which vanish
on $(-\infty,0]$ and have derivative one on $[\varepsilon,\infty)$.
The chain rule gives
\[
 \Delta_g\phi_\varepsilon(f)\ge\phi_\varepsilon'(f)\Delta_g f\ge0.
\]
Passing to the limit in distributions gives $\Delta_g f_+\ge0$.
This local form of the convex truncation argument requires no bound
on $u$ (cf.\ \cite[Lemma~A]{Kato72}, \cite[\S6.2, Proposition~6.6]{Ponce16}).
If $f_+$ were a positive constant, $f$ would be constant while
$\Delta_g f>0$ throughout $M$.
\end{proof}

\begin{proposition}\label{prop:bounded-comparison}
Let $g,h$ be conformal metrics on a connected Riemann surface.
Suppose $g$ is complete, $H_g>0$, and
$C^{-1}g\le h\le Cg$ for some $C\ge1$.
If $\lambda Q_g\le Q_h\le\Lambda Q_g$ for constants
$0<\lambda\le\Lambda$, then
\begin{equation}\label{eq:bounded-comparison}
 \lambda g\le h\le\Lambda g.
\end{equation}
\end{proposition}
\begin{proof}
Uniform equivalence bounds $u$ and hence the two positive parts in
Lemma~\ref{lem:truncations}. They are constant by
Lemma~\ref{lem:sublog} in the noncompact case and by the
maximum principle in the compact case. Both therefore vanish.
\end{proof}

\begin{remark}\label{rem:bounded-uniqueness}
Proposition~\ref{prop:bounded-comparison} still holds if $H_g\ge0$
and $H_g$ is positive somewhere. Indeed,
$H_g(1-\Lambda e^{-u})\le\Deltac_g u\le H_g(1-\lambda e^{-u})$
holds even at zeros of $H_g$ by the conformal change formula.
The two positive parts are again constant. If either were positive,
$u$ would be constant, while the bounds would force $\Deltac_g u\ne0$
wherever $H_g>0$.
If $H_g\equiv0$, then $Q_h=0$ and $u$ is bounded and harmonic,
so $h=cg$ for some $c>0$. On $\C$, uniqueness for uniformly equivalent
realizations of a fixed nonzero nonnegative quartic also follows
as in \cite[proof of Lemma~2.3]{ChenYeZhou20}. Indeed,
$u^2$ is bounded by uniform equivalence and subharmonic by
\eqref{eq:scalar}, since $u(1-e^{-u})\ge0$. Thus $u^2$ is constant,
so $u$ is constant and \eqref{eq:scalar} gives $u=0$ wherever $H_g>0$.
\end{remark}

\section{Comparison from the intrinsic decay exponent}\label{sec:weighted-distance}
Lemmas~\ref{lem:sublog} and~\ref{lem:truncations} reduce
Theorem~\ref{thm:rigidity} to the estimate $\log(h/g)=o(\log(1+r_g))$.
We obtain it by comparing the two intrinsic radii through weighted
lengths. Under global power bounds with $p<4$, the argument requires
only one metric to be complete.

\begin{theorem}\label{thm:actual-comparison}
Let $g,h$ be conformal metrics on a noncompact Riemann surface, and
fix $p\ge2$, $p\ne4$. Suppose that for each $q\in\{g,h\}$ and
\emph{every} $\varepsilon\in(0,1)$ there exist constants
$c_{q,\varepsilon},C_{q,\varepsilon}>0$ such that
\begin{equation}\label{eq:main-bounds}
 c_{q,\varepsilon}(1+r_q)^{-p-\varepsilon}\le H_q\le
 C_{q,\varepsilon}(1+r_q)^{-p+\varepsilon}\quad\text{on }M.
\end{equation}
Assume at least one metric is complete if $p<4$, and both are complete
if $p>4$. Then $\lambda Q_g\le Q_h\le\Lambda Q_g$ implies
$\lambda g\le h\le\Lambda g$ for all $0<\lambda\le\Lambda$.
\end{theorem}

Theorem~\ref{thm:rigidity} follows from Theorem~\ref{thm:actual-comparison}
once we identify the curvature hypotheses. For a complete metric $q$
of positive curvature, \eqref{eq:main-bounds} for every $\varepsilon\in(0,1)$
is equivalent to $p_q=p$. Put $R=1+r_q$.
By completeness $R\to\infty$ as $x$ leaves every compact set.
If $p_q=p$, then $R^{-p-\varepsilon}\le H_q\le R^{-p+\varepsilon}$ outside a
compact set for each fixed $\varepsilon>0$. On the remaining compact
set $H_qR^{p+\varepsilon}$ has a positive minimum and
$H_qR^{p-\varepsilon}$ a finite maximum. These extrema extend the
bounds to $M$.
Conversely, for $R>1$, \eqref{eq:main-bounds} implies
\[
 p-\varepsilon-\frac{\log C_{q,\varepsilon}}{\log R}
 \le\frac{-\log H_q}{\log R}\le
 p+\varepsilon-\frac{\log c_{q,\varepsilon}}{\log R}.
\]
Letting $R\to\infty$ and then $\varepsilon\downarrow0$ gives $p_q=p$.
A single fixed $\varepsilon$ would only bound the lower and upper limits.

The equivalence uses completeness because the radius of an incomplete
metric can remain bounded as $x$ leaves compact sets.
For every $p>4$, Example~\ref{ex:radial-one-complete} pairs such a
metric with a complete one. Both satisfy even the pure power bounds
and have the same positive quartic, but they are not uniformly
equivalent. Thus one complete metric does not suffice when $p>4$
in Theorem~\ref{thm:actual-comparison}.

For $H_q>0$, the metric $\widehat q=H_q^{1/2}q$ assigns to
a real tangent vector $X$ the length $ds_{\widehat q}(X)=H_q^{1/4}ds_q(X)
=\sqrt{2}\,Q_q(X^{1,0})^{1/4}$. Thus comparison of the quartics gives
\begin{equation}\label{eq:weight}
 \lambda^{1/4}\,ds_{\widehat g}\le ds_{\widehat h}\le\Lambda^{1/4}\,ds_{\widehat g}.
\end{equation}
The distance $d_{\widehat q}(o,x)$ is the infimum of the $\widehat q$-lengths
of curves from $o$ to $x$. On a rotationally symmetric plane centered
at $o$, the weighted length along a radial ray from radius $r$ to
infinity is $\int_r^\infty H_q(t)^{1/4}\,dt$. When this integral is
finite, the length from $o$ approaches a finite limit. The remaining
length still records the decay rate. On a general surface a point $x$
need not lie on a minimizing ray from $o$.
Let $\mathcal E_x$ consist of the locally rectifiable curves starting
at $x$ that eventually leave every compact subset of $M$, and set
\[
 D_q(x)=\inf_{\zeta\in\mathcal E_x}\int_\zeta ds_{\widehat q}
 \quad\text{in }[0,\infty].
\]
Local rectifiability is the same for both metrics by comparison on
compact sets, and escape depends only on the topology. Taking infima
over the same curves in \eqref{eq:weight} gives
\[
 \lambda^{1/4}T_g(x)\le T_h(x)\le\Lambda^{1/4}T_g(x),
 \qquad T_q(x)=d_{\widehat q}(o,x)\ \text{or}\ D_q(x).
\]
When $q$ is complete, we can join $x$ to $o$ and then follow a
ray to infinity. For an upper bound on $D_q(x)$ at large $r_q(x)$, however, this path returns too
close to $o$. We shall join $x$ to a ray while staying far from $o$.

\begin{lemma}\label{lem:ray}
Let $(N,q)$ be a connected complete noncompact Riemannian manifold of
nonnegative sectional curvature, and fix $o\in N$. For every
$\delta>0$ there is $R_\delta$ such that each $x$ with
$r=d_q(o,x)\ge R_\delta$ admits a unit-speed minimizing ray $\gamma$
from $o$ satisfying $d_q(x,\gamma(r))\le\delta r$.
\end{lemma}
\begin{proof}
Let $A\subset S_oN$ be the set of initial directions of rays. The
initial direction of any sufficiently long minimizing segment from $o$
lies within any prescribed angle of $A$ \cite[Lemma~3.2]{Greene97}.
Indeed, otherwise there are minimizing segments of lengths $L_j\to\infty$
whose initial directions $v_j$ remain a fixed positive angle from $A$.
After passage to a subsequence $v_j\to v_*$ in the unit tangent sphere.
For each fixed $T>0$ the segments eventually minimize up to $T$.
By continuity of distance and of the exponential map,
\[
 d_q(o,\exp_o(Tv_*))=\lim_{j\to\infty}d_q(o,\exp_o(Tv_j))=T .
\]
Thus $v_*\in A$, a contradiction.

Choose $\omega>0$ so small that $2\sin(\omega/2)<\delta$. For $r$
large, a minimizing segment from $o$ to $x$ makes initial angle less
than $\omega$ with a ray $\gamma$. Toponogov's hinge comparison
\cite[Theorem~12.2.2]{Petersen16}, applied to these two geodesics up
to length $r$, gives $d_q(x,\gamma(r))\le2r\sin(\omega/2)<\delta r$.
\end{proof}

\Needspace{10\baselineskip}
\begin{lemma}\label{lem:scale}
Let $q$ be a complete conformal metric on a noncompact Riemann surface and
suppose \eqref{eq:main-bounds} holds for every $0<\varepsilon<1$. The following limits are taken
as $x$ leaves every compact set. If $2\le p<4$, then
\[
 \frac{\log d_{\widehat q}(o,x)}{\log(1+r_q(x))}\longrightarrow 1-\frac p4.
\]
If $p>4$, then $0<D_q(x)<\infty$ and
\[
 \frac{\log D_q(x)}{\log(1+r_q(x))}\longrightarrow 1-\frac p4.
\]
\end{lemma}
\begin{proof}
Write $r=r_q(x)$. Fix $\varepsilon>0$ sufficiently small and put
$a_\pm=(p\pm\varepsilon)/4$. By \eqref{eq:main-bounds},
$c(1+r_q)^{-a_+}\le H_q^{1/4}\le C(1+r_q)^{-a_-}$, where $c,C>0$
may depend on $\varepsilon$ but not on $x$.

\prooflead{Distance from the base point ($2\le p<4$).}
Take $\varepsilon<4-p$ so that $a_+<1$.
Let $F(s)=\int_0^s(1+t)^{-a_+}\,dt$.
Since $r_q$ is $1$-Lipschitz, the change in $F(r_q)$ along any
rectifiable curve from $o$ to $x$ is at most
$\int (1+r_q)^{-a_+}\,ds_q$. For the opposite bound we integrate
along a minimizing $q$-segment. Together these estimates yield
\[
 c\int_0^r (1+t)^{-a_+}\,dt
 \le d_{\widehat q}(o,x)\le C\int_0^r (1+t)^{-a_-}\,dt .
\]
The two integrals are asymptotic to $r^{1-a_+}/(1-a_+)$ and
$r^{1-a_-}/(1-a_-)$, respectively. Taking logarithms and dividing
by $\log(1+r)$ puts the lower and upper limits between $1-a_+$
and $1-a_-$. Letting $\varepsilon\downarrow0$ proves the first claim.

\prooflead{Distance to infinity ($p>4$).}
Take $\varepsilon<p-4$ so that $a_->1$. By
Hopf--Rinow, $r_q$ tends to infinity along each curve in
$\mathcal E_x$. Applying the same radial lower bound to initial
segments of such a curve gives
$D_q(x)\ge c\int_r^\infty(1+t)^{-a_+}\,dt>0$.
For the upper bound, take $r$ sufficiently large. By
Lemma~\ref{lem:ray} with $\delta=1/2$ we can join $x$ to $\gamma(r)$ on a ray from $o$
by a minimizing $q$-segment of length at most $r/2$, then follow the
ray to infinity. Every point on the connecting segment has distance
at least $r/2$ from $o$. The two portions of the curve thus give
\[
 D_q(x)\le C\left[\frac r2(1+r/2)^{-a_-}
           +\int_r^\infty(1+t)^{-a_-}\,dt\right]
       \le C'(1+r)^{1-a_-}.
\]
For bounded $r$, it suffices to join $x$ first to a point of fixed
large radius to see that $D_q(x)<\infty$. At infinity its lower and
upper bounds decay as positive multiples of $(1+r)^{1-a_+}$ and
$(1+r)^{1-a_-}$, independently of the direction of $x$. Taking
logarithms, then letting $r\to\infty$ and $\varepsilon\downarrow0$ in
that order, gives the second limit.
\end{proof}

\begin{proof}[Proof of Theorems~\ref{thm:actual-comparison} and~\ref{thm:rigidity}]
To apply Lemma~\ref{lem:scale} to both metrics when $2\le p<4$,
we first show that completeness of one implies completeness of the other.
We may assume $g$ complete, interchanging $g$ and $h$ and replacing
$[\lambda,\Lambda]$ by $[1/\Lambda,1/\lambda]$ if necessary.
On every escaping curve $r_g\to\infty$. By the divergent lower
integral in Lemma~\ref{lem:scale}, every such curve has infinite
$\widehat g$-length and hence infinite $\widehat h$-length by
\eqref{eq:weight}. If $h$ were incomplete, Hopf--Rinow would give
a unit-speed $h$-geodesic inextendible in finite time. It must escape,
for otherwise a limiting unit tangent vector over a compact set would
allow a continuation. But \eqref{eq:main-bounds} bounds $H_h$ above,
and the geodesic would have finite $\widehat h$-length.
This proves completeness. In this case take $T_q(x)=d_{\widehat q}(o,x)$.

If $p>4$, both metrics are complete by assumption. Use $T_q(x)=D_q(x)$,
which is positive and finite by Lemma~\ref{lem:scale}.

In both cases \eqref{eq:weight} bounds $\log T_h-\log T_g$ at infinity.
Both radii tend to infinity by completeness. Using
$\log T_q=(1-p/4+o(1))\log(1+r_q)$ from Lemma~\ref{lem:scale}, we find
\[
 \frac{\log T_h}{\log(1+r_g)}
 =\frac{\log T_g+O(1)}{\log(1+r_g)}
 \longrightarrow 1-p/4 .
\]
Dividing by $\log T_h/\log(1+r_h)\to1-p/4\ne0$ gives
$\log(1+r_h)/\log(1+r_g)\to1$. This is where we use $p\ne4$.
Write $h=e^u g$ and $\vartheta=Q_h/Q_g\in[\lambda,\Lambda]$. In
$2u=\log\vartheta+\log H_g-\log H_h$, we have
$\log H_q=(-p+o(1))\log(1+r_q)$ for each metric. After division by $\log(1+r_g)$
the leading terms cancel, leaving
\begin{equation}\label{eq:little}
 |u(x)|=o\bigl(\log(1+r_g(x))\bigr).
\end{equation}

Lemma~\ref{lem:truncations} makes $(u-\log\Lambda)_+$ and
$(\log\lambda-u)_+$ weakly subharmonic. The growth estimate
\eqref{eq:little} allows us to apply Lemma~\ref{lem:sublog} to both.
They are constant, hence zero by Lemma~\ref{lem:truncations}.
This proves Theorem~\ref{thm:actual-comparison}. For complete $g,h$
with $p_g=p_h=p$, the equivalence proved above gives \eqref{eq:main-bounds}
and hence \eqref{eq:intro-comparison}. Taking $\lambda=\Lambda=1$ gives
uniqueness for a fixed quartic.
\end{proof}

\noindent\prooflead{The circular mean and the mass.}
The weighted distances compare the metrics directly. To see what
the exponent records about total curvature, we now express the
quartic in a plane coordinate.
For a complete metric $q$ with $H_q>0$, choose a plane coordinate
$z$ with $z(o)=0$ by Lemma~\ref{lem:log-order}. Write $\rho=|z|$,
$ds_q^2=2e^{-2U_q}|dz|^2$ and $P_q=H_qe^{-4U_q}$.

The distance estimate of Li and Tam \cite[Corollary~3.3]{LiTam91},
in the form of \cite[Lemma~2.2]{CaiLai24}, gives
\begin{equation}\label{eq:LiTam-distance}
 \frac{\log(1+r_q(z))}{\log|z|}\longrightarrow1-b_q.
\end{equation}
If $p_q$ exists, multiplication by the quotient in
\eqref{eq:actual-exponent} gives $-\log H_q/\log\rho\to(1-b_q)p_q$
uniformly on circles, even when $b_q=1$. Write $m_f(\rho)$ for the
angular mean of $f$ on $|z|=\rho$. Averaging $-\log P_q=4U_q-\log H_q$
and using \eqref{eq:mass-log-growth} yields
\[
 -\frac{m_{\log P_q}(\rho)}{\log\rho}
 \longrightarrow 4b_q+(1-b_q)p_q .
\]

\noindent\prooflead{Pointwise decay of the quartic coefficient.}
The circular mean suffices to compare two finite exponents.
For a lower or upper limit, the relevant sequences of points may
differ for the two metrics. We therefore need control of $U_q$
uniformly in angle.

For $2\le p_q<\infty$, it follows from \eqref{eq:actual-exponent} that
$0<H_q\le(1+r_q)^{-p_q/2}$ outside a compact set. As $r_q\to\infty$
by completeness, the curvature tends to zero and is therefore bounded.
Applied to the logarithmic conformal factor $\tfrac12\log 2-U_q$,
the estimate of Bonini--Ma--Qing \cite[Lemma~4.2]{BoniniMaQing18}
gives $U_q/\log\rho\to\gamma_q$ uniformly in angle. Their proof
\cite[\S4.3]{BoniniMaQing18} uses Taliaferro's isolated-singularity
theorem \cite[Theorem~2.1]{Taliaferro06} after inversion. Taking
circular means identifies $\gamma_q$ with $b_q$ by \eqref{eq:mass-log-growth}.

Up to this point the only use of a finite exponent in the pointwise
argument was to bound $H_q$. The limit $U_q/\log\rho\to b_q$
already determines the growth of $r_q$.
For any $\varepsilon>0$, $\sqrt2 e^{-U_q}$ lies between positive multiples
of $(1+\rho)^{-b_q-\varepsilon}$ and $(1+\rho)^{-b_q+\varepsilon}$.
We use $|dz|\ge|d\rho|$ on any path for the lower bound and the radial
segment for the upper bound, obtaining
\begin{equation}\label{eq:radial-bounds}
 c_\varepsilon\int_0^\rho (1+t)^{-b_q-\varepsilon}\,dt
 \le r_q(z)\le C_\varepsilon\int_0^\rho (1+t)^{-b_q+\varepsilon}\,dt .
\end{equation}
For $b_q<1$ and $\varepsilon<1-b_q$, the integrals have orders
$\rho^{1-b_q-\varepsilon}$ and $\rho^{1-b_q+\varepsilon}$, respectively.
For $b_q=1$, the upper bound alone implies
$0\le\log(1+r_q)/\log\rho\le\varepsilon+o(1)$. In both cases
$\log(1+r_q)/\log\rho\to1-b_q$ on letting $\varepsilon\downarrow0$. When $p_q$ exists,
we thus obtain, uniformly in angle,
\begin{equation}\label{eq:pointwise-coefficient}
 -\frac{\log P_q}{\log\rho}
 =4\frac{U_q}{\log\rho}
  +\frac{-\log H_q}{\log(1+r_q)}
   \frac{\log(1+r_q)}{\log\rho}
 \longrightarrow 4b_q+(1-b_q)p_q .
\end{equation}

Use the same coordinate for $g$ and $h$. The inequalities
$\lambda\le P_h/P_g\le\Lambda$ bound both $\log(P_h/P_g)$ and its
circular mean. Thus for finite exponents either calculation gives
$4b_g+(1-b_g)p_g=4b_h+(1-b_h)p_h$. In terms of the asymptotic area
ratios in \eqref{eq:area-ratio}, this reads
\begin{equation}\label{eq:mass-exponent-relation}
 (4-p_g)A_g=(4-p_h)A_h,\qquad A_q=1-b_q.
\end{equation}
At a common exponent $p\ne4$ the masses agree, and
Theorem~\ref{thm:total-curvature} gives $\lambda g\le h\le\Lambda g$
with the original constants. At $p=4$ both sides of
\eqref{eq:mass-exponent-relation} vanish for every mass. Given the Euclidean power order of $P$ instead,
Proposition~\ref{prop:power-coefficient} recovers the intrinsic
exponent at every realized mass below one.

For complete realizations of a fixed positive quartic, uniform
equivalence implies equality by Proposition~\ref{prop:bounded-comparison}.
If $p_g$ exists and differs from four, then $g=h$ exactly when
$p_h$ exists and equals $p_g$, by Theorem~\ref{thm:rigidity}.

More generally, uniform equivalence and comparable positive quartics
give $1+r_g\asymp1+r_h$ and $H_h/H_g=(Q_h/Q_g)(g/h)^2\asymp1$.
Both logarithms in \eqref{eq:actual-exponent} thus change by bounded
amounts, preserving any finite exponent.

\begin{corollary}\label{cor:pure-log}
Fix $p\ge2$, $p\ne4$, and let $g,h$ satisfy the completeness
assumptions of Theorem~\ref{thm:actual-comparison}.
Suppose that for $q=g,h$ there are constants $c_q,C_q>0$ and
$\alpha_q\in\R$ such that throughout $M$,
\[
 c_q\le H_q R_q^p\bigl(\log(e+r_q)\bigr)^{\alpha_q}\le C_q,
 \qquad R_q=1+r_q.
\]
If $\lambda Q_g\le Q_h\le\Lambda Q_g$ with $0<\lambda\le\Lambda$,
then $\lambda g\le h\le\Lambda g$ and $\alpha_g=\alpha_h$.
In particular, \eqref{eq:intro-comparison} holds under the pure power bounds
\begin{equation}\label{eq:pure-bounds}
 c_q(1+r_q)^{-p}\le H_q\le C_q(1+r_q)^{-p},\qquad q=g,h .
\end{equation}
\end{corollary}
\begin{proof}
For each $\varepsilon>0$, the logarithmic factors lie between
positive multiples of $R_q^{-\varepsilon}$ and $R_q^\varepsilon$.
Theorem~\ref{thm:actual-comparison} thus gives $\lambda g\le h\le\Lambda g$.
Both metrics are now complete, $R_g\asymp R_h$ and $H_g\asymp H_h$.
Comparing the two curvature bounds gives
$(\log(e+r_g))^{\alpha_g-\alpha_h}\asymp1$, forcing $\alpha_g=\alpha_h$.
\end{proof}

\begin{remark}
The proof of Theorem~\ref{thm:actual-comparison} uses two features of surfaces. The logarithm
of $h/g$ is scalar, and $H_g\ge0$ gives both the Laplacian comparison
in Lemma~\ref{lem:sublog} and the hinge comparison in Lemma~\ref{lem:ray}.
In higher dimensions $g^{-1}h$ is an endomorphism, and positive
holomorphic sectional curvature need not imply nonnegative Ricci
curvature \cite[p.~17]{NiZheng18}. For uniform equivalence under
comparable positive quartics and two-sided bounds
$H_q\asymp(1+r_q)^{-p}$ in all directions with a common $0\le p<4$,
see \cite[Proposition~4.8]{Companion}.
\end{remark}

When the exponents differ, comparability of the quartics still
preserves finiteness of weighted length on every escaping curve.

\begin{corollary}\label{cor:sides}
On a noncompact Riemann surface, two complete conformal metrics with comparable
positive quartics cannot have intrinsic decay exponents
$2\le p_g<4<p_h$.
\end{corollary}
\begin{proof}
For exponent $p<4$, the lower integral in Lemma~\ref{lem:scale}
makes the weighted length of every escaping curve infinite.
For $p>4$, integrating along one minimizing ray produces an escaping
curve of finite weighted length. These properties are incompatible
with \eqref{eq:weight}.
\end{proof}

On either side of four, the same weighted distances give the
growth rate of the metric ratio.

\begin{corollary}[Ordering at distinct exponents]\label{cor:ordered-exponents}
Let $g,h$ be complete conformal metrics with comparable positive quartics on a
noncompact Riemann surface. Suppose either $2\le p_g<p_h<4$ or
$4<p_g<p_h<\infty$. Then
\[
 \lim_{x\to\infty}\frac{\log(h/g)}{\log(1+r_g)}
 =\frac{2(p_h-p_g)}{4-p_h}.
\]
When $Q_g=Q_h$, one has $g<h$ everywhere in the first case and
$h<g$ everywhere in the second.
\end{corollary}
\begin{proof}
Take $T_q=d_{\widehat q}(o,\cdot)$ if $p_h<4$ and $T_q=D_q$ if $p_g>4$.
The length comparison \eqref{eq:weight} gives $\log T_h-\log T_g=O(1)$.
Lemma~\ref{lem:scale} therefore yields
$\log(1+r_h)/\log(1+r_g)\to(4-p_g)/(4-p_h)$.
With $u=\log(h/g)$, substitute this limit in
$2u=\log(Q_h/Q_g)+\log H_g-\log H_h$ to obtain the formula.

Suppose now that $Q_g=Q_h$. If $p_h<4$, then $u\to+\infty$
by the formula just proved, so $u$ attains its minimum. A negative minimum contradicts \eqref{eq:scalar}.
A zero minimum forces $u\equiv0$ by the strong maximum principle
applied to $\Deltac_g u-c(x)u=0$, where
$c(x)=H_g(x)\int_0^1 e^{-su(x)}\,ds>0$.
Thus $u>0$. If $p_g>4$, then $u\to-\infty$ and the same argument at its
maximum gives $u<0$.
\end{proof}

Both orders occur in continuous families. For each nondegenerate compact
interval $J\subset(2,4)$ or $J\subset(4,\infty)$,
Corollary~\ref{cor:full-window} realizes every exponent in $J$ for one
quartic, with uniform constants in \eqref{eq:pure-bounds}.

The proof of Theorem~\ref{thm:actual-comparison} recovers the ratio
of the logarithmic radii by dividing two quantities with common
limit $1-p/4$. At $p=4$ this limit vanishes and the quotient is
undetermined. Even the pure power bounds $H_q\asymp(1+r_q)^{-4}$
give only
\[
 d_{\widehat q}(o,x)\asymp\int_0^{r_q(x)}\frac{ds}{1+s}
 =\log(1+r_q(x)).
\]
Indeed, radial variation bounds the length of every path from below,
and a minimizing $q$-segment gives the upper bound. For a fixed
quartic this compares $\log(1+r_g)$ and $\log(1+r_h)$ up to constants.
In the family of Theorem~\ref{thm:full-endpoint} with $\alpha=\beta=0$,
all members have exponent four, yet the limit
$H_{q_b}r_b^4\to4/(1-b)^4$ distinguishes them.
For $H_q\sim c_qr_q^{-4}$, the weighted line element along
a minimizing ray is asymptotic to
$c_q^{1/4}\,d\log r_q$. To recover the scale of $\log r_q$ from the
weighted distance, we must retain this coefficient for points off the ray.

\section{Comparison for fourth-power curvature profiles}\label{sec:critical-profile}

For the general profile $H_q\sim c_qr_q^{-4}[f(\log r_q)]^4$, put
$t_q=\log r_q$. Along a unit-speed minimizing ray from $o$, the
weighted length element is now asymptotic to $c_q^{1/4}f(t_q)\,dt_q$.
For $f>0$ continuous on $[t_0,\infty)$, set
\begin{equation}\label{eq:critical-J}
 J(t)=
 \begin{cases}
 \displaystyle\int_{t_0}^t f(v)\,dv, & \displaystyle\int_{t_0}^\infty f(v)\,dv=\infty,\\[4pt]
 \displaystyle\int_t^\infty f(v)\,dv, & \displaystyle\int_{t_0}^\infty f(v)\,dv<\infty .
 \end{cases}
\end{equation}
In the first case let $T_q(x)=d_{\widehat q}(o,x)$, and in the second
let $T_q(x)=D_q(x)$, the weighted distance to infinity.
Lemma~\ref{lem:critical-one-distance} gives $T_q\sim c_q^{1/4}J(t_q)$
even off the ray. The proof of Theorem~\ref{thm:primitive-profile}
then compares $T_h$ and $T_g$. If $J$ is regularly varying with
index $\eta\ne0$, the limit of $J(t_h)/J(t_g)$ determines that of
$t_h/t_g$ because $a\mapsto a^\eta$ is strictly monotone.

The profile itself gives
\[
 -\frac{\log H_q}{t_q}=4-4\frac{\log f(t_q)}{t_q}+o(1).
\]
Along a minimizing ray, $t_q$ takes every sufficiently large value.
Thus $p_q=4$ is equivalent to $\log f(t)=o(t)$ for this profile.
We use this extra condition only to compute the growth rate
of $h/g$ in \eqref{eq:critical-factor-ratio}.

\subsection{Weighted distance for a fourth-power profile}

When the radial integral converges, Lemma~\ref{lem:ray} places $x$
within $o(r_q(x))$ of a ray. If $f$ oscillates, this alone does not
control the weighted cost of joining the ray relative to the tail
$J(\log r_q(x))$. We instead construct an escaping path along which
$r_q$ increases at speed at least $1-\varepsilon$ almost everywhere.
This lets us integrate in the radial variable without losing the
leading constant.

\begin{lemma}\label{lem:outward-path}
Let $(N,q)$ be a connected complete noncompact Riemannian manifold of nonnegative
sectional curvature, and put $r=d_q(o,\cdot)$. Given $0<\varepsilon<1$,
from each point $x$ sufficiently far from $o$ there is a piecewise
unit-speed geodesic path $\gamma:[0,\infty)\to N$ starting at $x$ such that
$(r\circ\gamma)'\ge1-\varepsilon$ almost everywhere.
\end{lemma}

\begin{proof}
Write $r_0=r(x)$. By Lemma~\ref{lem:ray}, for any small $\delta>0$
and all sufficiently large $r_0$ there is a ray $\sigma$ from $o$
with $d_q(x,\sigma(r_0))\le\delta r_0$. Following the argument after
\cite[Lemma~3.2]{Greene97}, take $z=\sigma(2r_0)$ and let $\gamma$
be a unit-speed minimizing segment from $x$ to $z$. We use only
its first $r_0/2$ units of length. This keeps both sides at the moving
vertex of the triangle $o,\gamma(t),z$ comparable to $r_0$ while
the excess stays small. Indeed, the length $L$ of the segment satisfies $r_0\le L\le(1+\delta)r_0$. For $y=\gamma(t)$ with
$0\le t\le r_0/2$, the distances $a=r(y)$ and $b=d_q(y,z)=L-t$
are both at least $r_0/2$, and $a+b\le r_0+L$.

Let $\omega$ be the angle at $y$ between the forward tangent and
any minimizing direction toward $o$. Toponogov comparison for the
triangle with opposite side $d_q(o,z)=2r_0$ gives
\[
 1+\cos\omega\le\frac{(a+b)^2-4r_0^2}{2ab}\le8\delta+2\delta^2 .
\]
Choose $\delta$ so that the last bound is at most $\varepsilon$.

To estimate the radial increment even at a cut point, put
$a(t)=r(\gamma(t))$ and compare at the forward endpoint $\gamma(t+h)$,
where $0\le t<t+h\le r_0/2$. Choose any unit vector $v_h$ tangent there to
a minimizing segment toward $o$. By the angle estimate at that point,
$\langle-\dot\gamma(t+h),v_h\rangle_q\ge1-\varepsilon$.
Hinge comparison with sides $h$ and $a(t+h)$ yields
$a(t)^2\le a(t+h)^2+h^2-2h\,a(t+h)(1-\varepsilon)$. Hence
\[
 \liminf_{h\downarrow0}\frac{a(t+h)-a(t)}h
 \ge\lim_{h\downarrow0}
 \frac{2(1-\varepsilon)a(t+h)-h}{a(t+h)+a(t)}
 =1-\varepsilon .
\]
The Lipschitz function $a$ therefore has $a'\ge1-\varepsilon$ almost
everywhere. Integrating up to $r_0/2$ and repeating from the endpoint
gives $r_{j+1}\ge (1+(1-\varepsilon)/2)r_j$ for successive starting
radii. In particular, the lengths $r_j/2$ have divergent sum. The concatenated
path is defined on $[0,\infty)$ and has the asserted radial speed.
\end{proof}

The outward path gives the upper bound for the tail. A radial
primitive gives the lower bound in both cases of \eqref{eq:critical-J}.

\begin{lemma}\label{lem:critical-one-distance}
Let $q$ be a complete metric of positive Gaussian curvature on a
noncompact surface $M$. Suppose, as $x$ leaves compact sets, that
\[
 H_q(x)\sim c_q\,r_q(x)^{-4}[f(\log r_q(x))]^4,\qquad c_q>0 .
\]
Then $T_q(x)\sim c_q^{1/4}J(\log r_q(x))$.
\end{lemma}

\begin{proof}
Put $W(\tau)=f(\log\tau)/\tau$. Given $0<\varepsilon<1$, choose
$R>e^{t_0}$ so that $H_q^{1/4}/(c_q^{1/4}W(r_q))$ lies between
$1-\varepsilon$ and $1+\varepsilon$ wherever $r_q\ge R$.
To bound weighted lengths from below, set
$\Phi_R(s)=\int_R^{\max\{R,s\}}W(\tau)\,d\tau$.
This primitive is locally Lipschitz, constant below $R$, and has
derivative $W$ above $R$. Along an absolutely continuous curve
$\gamma:[u,v]\to M$, write $\rho=r_q\circ\gamma$.
Since $r_q$ is $1$-Lipschitz and $\rho'=0$ almost everywhere on
$\{\rho=R\}$, the chain rule and the exterior bound give
\[
 |\Phi_R(\rho(v))-\Phi_R(\rho(u))|
 \le \int_{\{t:\,\rho(t)>R\}} W(\rho(t))\,|\dot\gamma(t)|_q\,dt
 \le \frac{1}{(1-\varepsilon)c_q^{1/4}}\int_\gamma ds_{\widehat q}.
\]

Fix $x$ with $r=r_q(x)>R$. If $\int_{t_0}^\infty f(t)\,dt=\infty$,
apply the bound to curves from $o$ to $x$. For the upper bound,
take a minimizing $q$-segment from $o$. Its first $R$ units have
weighted length at most $C_R=R\max_{\overline B_q(o,R)}H_q^{1/4}$,
and $r_q$ increases at unit speed along the segment. Hence
\[
 (1-\varepsilon)c_q^{1/4}\int_R^r W(\tau)\,d\tau
 \le d_{\widehat q}(o,x)\le
 C_R+(1+\varepsilon)c_q^{1/4}\int_R^r W(\tau)\,d\tau .
\]
Here $\int_R^r W(\tau)\,d\tau=J(\log r)-J(\log R)$ and $J(\log r)\to\infty$.

\needspace{4\baselineskip}
If $\int_{t_0}^\infty f(t)\,dt<\infty$, apply the same bound to initial
segments of any escaping curve from $x$. Completeness gives $r_q\to\infty$
along the curve, even if it reenters $B_q(o,R)$. For all sufficiently
large $r$, Lemma~\ref{lem:outward-path} supplies an escaping curve
from $x$ with $ds_q\le(1-\varepsilon)^{-1}dr_q$. Thus
\[
 (1-\varepsilon)c_q^{1/4}\int_r^\infty W(\tau)\,d\tau
 \le D_q(x)\le
 \frac{1+\varepsilon}{1-\varepsilon}\,c_q^{1/4}
 \int_r^\infty W(\tau)\,d\tau .
\]
The tail equals $J(\log r)$. In both cases divide by $c_q^{1/4}J(\log r)$,
let $r\to\infty$, and then let $\varepsilon\downarrow0$.
\end{proof}

\subsection{Comparison of the leading terms}\label{sec:leading-terms}

\begin{proof}[Proof of Theorem~\ref{thm:primitive-profile}]
The ratio $ds_{\widehat h}/ds_{\widehat g}=\vartheta^{1/4}$ tends to
$k=\kappa^{1/4}$. To pass this limit to $T_h/T_g$, we must account
for paths that meet a fixed compact set. Given $0<\varepsilon<k$,
choose a smooth compact domain $K$ with $o\in\operatorname{int}K$ such that
$k-\varepsilon\le\vartheta^{1/4}\le k+\varepsilon$ outside $\operatorname{int}K$.

If $\int_{t_0}^\infty f(t)\,dt=\infty$, take $x\notin K$ and let $E_q(x)$ be the
infimum of $\widehat q$-lengths from $\partial K$ to $x$ outside
$\operatorname{int}K$. Taking the last exit from $K$ gives the lower bound.
For the upper bound apply the triangle inequality at the initial
point of an exterior path, whose distance from $o$ is at most
$C_q=\max_{y\in\partial K}d_{\widehat q}(o,y)$. Comparing the
same exterior paths in the two metrics, we obtain
\[
 \begin{gathered}
 E_q(x)\le d_{\widehat q}(o,x)\le E_q(x)+C_q,\\
 (k-\varepsilon)E_g(x)\le E_h(x)\le(k+\varepsilon)E_g(x).
 \end{gathered}
\]
By Lemma~\ref{lem:critical-one-distance} both distances diverge.
The bounded initial distances therefore give
$E_q(x)/d_{\widehat q}(o,x)\to1$ for $q=g,h$.

If $\int_{t_0}^\infty f(t)\,dt<\infty$, then $D_g(x),D_h(x)\to0$ by the same lemma.
Choose a compact domain $K'$ with $K\subset\operatorname{int}K'$.
Compactness of the disjoint boundaries gives a positive lower bound
$\delta=\min_{q=g,h}d_{\widehat q}(\partial K',\partial K)>0$.
From outside $K'$, every path meeting $K$ has weighted length at
least $\delta$ in either metric. Once both infima are smaller than
$\delta$, they may therefore be taken over the same escaping curves
avoiding $K$. This gives
\[
 (k-\varepsilon)D_g(x)\le D_h(x)\le(k+\varepsilon)D_g(x).
\]
Letting $\varepsilon\downarrow0$ in either case yields $T_h/T_g\to k$.

We now recover the ratio of the logarithmic radii $t_q=\log r_q$.
By Lemma~\ref{lem:critical-one-distance},
\[
 \frac{J(t_h)}{J(t_g)}\sim
 \left(\frac{c_g}{c_h}\right)^{1/4}\frac{T_h}{T_g}
 \longrightarrow (\kappa c_g/c_h)^{1/4}=\ell^\eta .
\]
Fix $0<a<\ell<a'$. By regular variation the ratios
$J(at_g)/J(t_g)$ and $J(a't_g)/J(t_g)$ tend to $a^\eta$ and $(a')^\eta$.
For $\eta\ne0$ these limits lie on opposite sides of $\ell^\eta$.
Thus $J(t_h)$ eventually lies strictly between $J(at_g)$ and $J(a't_g)$.
Strict monotonicity of $J$, increasing for the primitive and
decreasing for the tail, gives in either case
\[
 a<\frac{t_h}{t_g}<a'.
\]
Letting $a\uparrow\ell$ and $a'\downarrow\ell$ gives \eqref{eq:critical-radius-ratio}.

We deduce the sharp bounds from a relation between $\ell$ and the masses.
Fix a common plane coordinate $z$ with $z(o)=0$ by
Lemma~\ref{lem:log-order}, and let $\rho=|z|$. The Li--Tam estimate
\eqref{eq:LiTam-distance} gives $t_q/\log\rho\to1-b_q$ for each
metric. Consequently,
\[
 1-b_h
 =\lim_{\rho\to\infty}\frac{t_h}{\log\rho}
 =\lim_{\rho\to\infty}\left(\frac{t_h}{t_g}\,\frac{t_g}{\log\rho}\right)
 =\ell(1-b_g).
\]
This identity remains valid at mass one. Put
$\lambda=\inf_M\vartheta$ and $\Lambda=\sup_M\vartheta$.
Positivity, continuity and the limit $\vartheta\to\kappa>0$ give
$0<\lambda\le\Lambda<\infty$. If $\ell\le1$, then $b_g\le b_h$ and
Theorem~\ref{thm:total-curvature} gives $h\le\Lambda g$.
If $\ell\ge1$, we have $b_h\le b_g$, and the same theorem applied
to $Q_g\le\lambda^{-1}Q_h$ yields $h\ge\lambda g$.
Both bounds hold when $c_h=\kappa c_g$, for then $\ell=1$.

To compute the growth rate of $h/g$ for general $\ell$, substitute
the profiles into $2\log(h/g)=\log\vartheta+\log H_g-\log H_h$.
This yields
\[
 2\log(h/g)=4(t_h-t_g)+4\bigl(\log f(t_g)-\log f(t_h)\bigr)
              +\log\vartheta+\log(c_g/c_h)+o(1).
\]
Now assume $\log f(t)=o(t)$. As $t_h/t_g\to\ell\in(0,\infty)$,
both logarithms involving $f$ are $o(t_g)$. Dividing by $2t_g$ gives
\begin{equation}\label{eq:critical-factor-ratio}
 \frac{\log(h/g)}{\log r_g}\longrightarrow 2(\ell-1).
\end{equation}
\end{proof}

For a fixed quartic and a power of the logarithm, the index of $J$
can be computed explicitly.

\begin{corollary}[A logarithmic power for a fixed quartic]\label{cor:critical-leading}
Let $g,h$ be complete conformal metrics with the same positive curvature
quartic on a noncompact Riemann surface. Suppose that for $q=g,h$,
with a common $\alpha\in\R\setminus\{4\}$ and constants $c_q>0$,
\[
 H_q(x)\sim c_q r_q(x)^{-4}(\log r_q(x))^{-\alpha}\qquad(x\to\infty).
\]
Writing $\ell=(c_g/c_h)^{1/(4-\alpha)}$, one has
\[
 \frac{\log r_h}{\log r_g}\longrightarrow\ell,
 \qquad \frac{\log(h/g)}{\log r_g}\longrightarrow2(\ell-1).
\]
If $c_g=c_h$ (equivalently $\ell=1$), then $h=g$. If $\ell>1$ then $h>g$ everywhere, and
if $\ell<1$ then $h<g$ everywhere.
\end{corollary}
\begin{proof}
Take $t_0>0$ and $f(t)=t^{-\alpha/4}$. For
$\eta=1-\alpha/4\ne0$, \eqref{eq:critical-J} gives
\[
 J(t)=
 \begin{cases}
 (t^\eta-t_0^\eta)/\eta,&\alpha<4,\\
 t^\eta/|\eta|,&\alpha>4 .
 \end{cases}
\]
In both cases $J$ has index $\eta$, and $\log f(t)=o(t)$.
Both limits and the equality $h=g$ for $c_h=c_g$ now follow
from Theorem~\ref{thm:primitive-profile} with $\vartheta\equiv1$.
If $\ell>1$, the identity $1-b_h=\ell(1-b_g)$ in that proof
gives $b_h\le b_g$. Equality would force $h=g$ by
Corollary~\ref{cor:mass-identifies}, contrary to $\ell>1$.
Thus $b_h<b_g$, and the same corollary gives $h>g$ everywhere.
The case $\ell<1$ follows by symmetry.
\end{proof}

The conclusions persist if both profiles are multiplied by a positive
continuous slowly varying factor $L(\log r_q)$.
For $f(t)=t^{-\alpha/4}L(t)^{1/4}$, Karamata's theorem
\cite[Theorem~1.5.11]{BGT87} gives $J(t)\sim tf(t)/|\eta|$,
where $\eta=1-\alpha/4\ne0$. Also $\log f(t)=o(t)$. Regular variation of $f$ itself is unnecessary.
For $f(t)=t^{-\alpha/4}(1+d\sin t)$, $0<d<1$, integration by parts gives
$J(t)\sim t^\eta/|\eta|$, although
$f(2t)/f(t)$ has no limit.

For a pure logarithmic power the expansion of the conformal factor
shows how the mass enters $c_q$. Suppose
$H_q\sim c_q r_q^{-4}(\log r_q)^{-\alpha}$, now allowing $\alpha=4$.
Then $p_q=4$. By \eqref{eq:pointwise-coefficient},
$P_q=\rho^{-4+o(1)}$ uniformly on circles. Thus $-2P_q$ is bounded
and $\alpha_1(-2P_q)=1$ (see Section~\ref{sec:power-coefficient}).
The integrability condition of
Chen--Ye--Zhou~\cite[Theorem~1.1]{ChenYeZhou20} follows from
\cite[Lemma~2.2]{ChenYeZhou20}. For $0<b=b_q<1$, their theorem
gives a solution of $\Delta_0U=2P_qe^{2U}$ with $U=b\log\rho+C+o(1)$.
The metric $2e^{-2U}|dz|^2$ has mass $b$ and is complete since
$e^{-U}\asymp\rho^{-b}$. Thus $U=U_q$ by Corollary~\ref{cor:mass-identifies}.
Integrate $\sqrt2 e^{-U_q}\sim\sqrt2 e^{-C}\rho^{-b}$ along a radius for the upper bound
and use $|dz|\ge|d\rho|$ on every path for the lower bound.
With $P_q=H_qe^{-4U_q}$ this gives
\[
 r_q\sim\frac{\sqrt2 e^{-C}}{1-b}\rho^{1-b},\qquad
 \rho^4P_q(\log\rho)^\alpha\longrightarrow\tfrac14 c_q(1-b)^{4-\alpha}.
\]
For fixed $P$ and $\alpha$, the second limit shows that
$c_qA_q^{4-\alpha}$ is independent of $q$ among realizations with
$A_q=1-b_q>0$. When $\alpha\ne4$ this recovers
$\ell=A_h/A_g$ in Corollary~\ref{cor:critical-leading}.
The expansion of Chen--Ye--Zhou requires $b<1$ here.

\subsection{A common leading coefficient at the exceptional logarithmic power}

At $\alpha=4$, $J(t)=\log(t/t_0)$ gives $J(at)/J(t)\to1$ for every $a>0$.
For fixed $P$, the limit $\rho^4P(\log\rho)^4\to c_q/4$ makes $c_q$
independent of $b<1$. It remains to see whether a single quartic
can realize this common leading term for every $0<b<1$.
Even a further factor $(\log\log r)^{-\beta}$ leaves $J$ slowly varying,
as the substitution $v=\log t$ shows for $f(t)=t^{-1}(\log t)^{-\beta/4}$.
For each such profile, one quartic suffices for all $0<b<1$.

\begin{theorem}\label{thm:full-endpoint}
Fix $\alpha,\beta\in\R$. There is a positive quartic on $\C$ with a
family of complete realizations $q_b$, $0<b<1$, such that $q_b$ has
total curvature $2\pi b$ and, with $r_b(z)=d_{q_b}(0,z)$,
\begin{equation}\label{eq:nonunique-leading-term}
 H_{q_b} r_b^4(\log r_b)^\alpha(\log\log r_b)^\beta
 \longrightarrow 2^{\,2-\alpha}(1-b)^{\alpha-4}
 \qquad (|z|\to\infty).
\end{equation}
The family is continuous in $C^\infty_{\rm loc}$. If $b_1<b_2$, then
$q_{b_2}<q_{b_1}$ everywhere and $q_{b_1}/q_{b_2}\to\infty$ at infinity.
For $\beta=0$ and every compact interval $I\subset(0,1)$, there are
constants $0<c_I\le C_I$ such that
\begin{equation}\label{eq:nonunique-uniform-bounds}
 c_I\le H_{q_b}(1+r_b)^4\bigl(\log(e+r_b)\bigr)^\alpha\le C_I
 \qquad(b\in I,\ z\in\C).
\end{equation}
\end{theorem}

\begin{proof}
Put $s=|z|^2$ and prescribe $Q(z,\xi\partial_z)=\mathcal P(s)|\xi|^4$ with
\[
 \mathcal P(s)=(1+s)^{-2}\bigl(\log(e+s)\bigr)^{-\alpha}
                  \bigl(\log\log(e^e+s)\bigr)^{-\beta}.
\]
This is \eqref{eq:family-P} with $\nu=2$. Proposition~\ref{prop:family-geometry}(i) gives the complete metrics $q_b$,
their masses, strict order and the divergence of $q_{b_1}/q_{b_2}$ for $b_1<b_2$.
Part~(ii) gives continuity. Since $p_{q_b}=4$, the scale factor
$B_b$ in the change of radius drops out of \eqref{eq:family-exponent}.
Indeed, $\log r_b\sim((1-b)/2)\log s$ and
$\log\log r_b\sim\log\log s$. Thus only the first logarithm
contributes a constant to \eqref{eq:family-fourth-power}, giving
$4(1-b)^{-4}((1-b)/2)^\alpha=2^{2-\alpha}(1-b)^{\alpha-4}$.
For $\beta=0$, \eqref{eq:family-uniform-bounds} gives \eqref{eq:nonunique-uniform-bounds}.
\end{proof}

For $\alpha=\beta=0$ the coefficient $4/(1-b)^4$ distinguishes all
members with $0<b<1$. At mass one the same quartic gives
$H_{q_1}\sim1/(4r_1^2)$ (Proposition~\ref{prop:radial-endpoint}).
The behavior is different at the exceptional logarithmic power.

\begin{corollary}\label{cor:nonunique-leading-term}
For each $\beta\in\R$ there is a positive quartic on $\C$ with a
continuous family of complete realizations with
\[
 H_{q_b}r_b^4(\log r_b)^4(\log\log r_b)^\beta\longrightarrow\tfrac14,
 \qquad 0<b<1 .
\]
No two members are uniformly equivalent or isometric.
\end{corollary}
\begin{proof}
Set $\alpha=4$ in Theorem~\ref{thm:full-endpoint}. The metric ratios are
unbounded, and the distinct total curvatures $2\pi b$ rule out isometries.
\end{proof}

For each fixed $\beta$, \eqref{eq:family-asymptotics} gives
$\log r_{b_2}/\log r_{b_1}\to(1-b_2)/(1-b_1)$ despite the common
leading term. At mass one the exponent and the coefficient $1/4$
persist, but the logarithmic factors change. For the same quartic,
$H_{q_1}r_1^4(\log r_1)^\beta\to1/4$
by Proposition~\ref{prop:radial-endpoint}.
The total curvature distinguishes the realizations throughout the family.

\section{Total curvature and complete realizations}\label{sec:total-curvature}

In Sections~\ref{sec:weighted-distance} and~\ref{sec:critical-profile}
the common metric $\widehat q=\sqrt{H_q}\,q$ supplied a length
element for comparing intrinsic distances. Its area element gives a
direct relation between the pointwise order of realizations of a
fixed $Q$ and their total curvatures. Indeed,
\begin{equation}\label{eq:shared-background}
 H_q\,dA_q=\sqrt{H_q}\,dA_{\widehat q}.
\end{equation}
Thus $g\ge h$ implies $H_g\le H_h$ and hence $b_g\le b_h$.
For complete realizations the converse holds, with no assumption on
the behavior of either curvature at infinity. Corollary~\ref{cor:mass-identifies} makes the order strict when
the masses differ. Section~\ref{sec:mass-interval} determines which
masses occur.

\subsection{Comparison by total curvature}\label{sec:mass-comparison}

\begin{theorem}\label{thm:total-curvature}
Let $g,h$ be complete conformal metrics of positive Gaussian curvature
on a noncompact Riemann surface $M$, and put
\[
 b_q=\frac{1}{2\pi}\int_M H_q\,dA_q,\qquad q=g,h .
\]
Then $0<b_q\le1$. If $b_g\le b_h$ and $Q_h\le\Lambda Q_g$ for some
$\Lambda>0$, then $h\le\Lambda g$. In particular, if $b_g=b_h$, then
\[
 \lambda Q_g\le Q_h\le\Lambda Q_g
 \quad\Longrightarrow\quad \lambda g\le h\le\Lambda g
 \qquad(0<\lambda\le\Lambda).
\]
\end{theorem}

The conformal type of $M$ and the bound $b_q\le1$ follow from the
theorems of Cohn--Vossen and Huber~\cite{CohnVossen35,Huber57}.
We record these consequences together with the logarithmic growth
estimates in the plane coordinate used in
Sections~\ref{sec:weighted-distance} and~\ref{sec:critical-profile}.
For the comparison below it is essential that the circular maximum
and the circular mean of the potential have the same logarithmic
slope, namely $b_q$. Write $M_U(R)$ and $m_U(R)$ for the
maximum and mean of $U$ on $|z|=R$, the latter taken with respect to
$d\theta/(2\pi)$. For $z=x+\ii y$, put
$\Delta_0=\partial_x^2+\partial_y^2$ and $dA_0=dx\,dy$.

\begin{lemma}[The conformal plane and logarithmic growth]\label{lem:log-order}
Let $U$ be a smooth subharmonic function on $\C$ with
$U(z)\le C+L\log(2+|z|)$ for some $L\ge0$. Then its normalized
mass $b=(2\pi)^{-1}\int_{\C}\Delta_0 U\,dA_0$ is finite and
\begin{equation}\label{eq:mass-log-growth}
 \lim_{R\to\infty}\frac{M_U(R)}{\log R}
 =\lim_{R\to\infty}\frac{m_U(R)}{\log R}=b,
 \qquad U(z)\le M_U(1)+b\log|z|\quad(|z|\ge1).
\end{equation}
If $q$ is a complete conformal metric of positive Gaussian curvature on a
noncompact Riemann surface $M$, then $M$ is conformally $\C$.
In any plane coordinate its potential $U_q$, defined by
$ds_q^2=2e^{-2U_q}|dz|^2$, satisfies \eqref{eq:mass-log-growth}
with $b=b_q\in(0,1]$.
\end{lemma}

\begin{proof}
On a concentric annulus the harmonic interpolant of the two boundary
maxima is affine in $\log|z|$ and bounds $U$ from above. This makes
$t\mapsto M_U(e^t)$ convex. Its secant slopes from $t=0$ are
nondecreasing and bounded above by the growth assumption. Denote their
limit by $a_*$. Then
$M_U(R)/\log R\to a_*$ and $M_U(R)\le M_U(1)+a_*\log R$
for $R\ge1$.

To compare maximum and mean, apply the Poisson inequality on $|z|<2R$
to the nonnegative superharmonic function $M_U(2R)-U$. At a point of
$|z|=R$ where $U=M_U(R)$, the Poisson kernel relative to angular
probability measure is at least $(2R-R)/(2R+R)=1/3$. Hence
\[
 0\le M_U(2R)-m_U(2R)
 \le 3\bigl(M_U(2R)-M_U(R)\bigr)=o(\log R),
\]
so $m_U(R)/\log R\to a_*$. By the divergence theorem,
$t m_U'(t)=(2\pi)^{-1}\int_{|z|<t}\Delta_0U\,dA_0$.
Integrating against $dt/t$ yields
\[
 \frac{m_U(R)-m_U(1)}{\log R}
 =\frac{1}{\log R}\int_1^R
   \left(\frac{1}{2\pi}\int_{|z|<t}\Delta_0 U\,dA_0\right)
   \frac{dt}{t}.
\]
The disk masses increase to $b$, possibly infinite. Their logarithmic
average has the same limit, while the left side tends to $a_*$. Thus
$b=a_*<\infty$.

For a complete $q$ with $H_q>0$, the negative part of its curvature
vanishes. The Cohn--Vossen inequality and Huber's compactification
theorem give $0<b_q\le\chi(M)$ and a conformal compactification by
finitely many points \cite{CohnVossen35,Huber57}, as summarized in
\cite[Theorem~1.1 and Proposition~1.3]{HulinTroyanov92}.
If the compactification has genus $j$ and $k\ge1$ punctures, then
$2-2j-k=\chi(M)>0$ forces $j=0$ and $k=1$. Thus $M$ is conformally
the sphere minus one point, hence biholomorphic to $\C$, and $b_q\le1$.
In a plane coordinate,
$\Delta_0U_q=2H_qe^{-2U_q}>0$ and $\Delta_0U_q\,dA_0=H_q\,dA_q$
by the curvature formula.
To check the growth assumption, write
$ds_q^2=e^{-2(U_q-\frac12\log 2)}|dz|^2$.
Applied to the subharmonic function $U_q-\tfrac12\log 2$, the
completeness criterion of Belegradek and Hu
\cite[Theorem~1.1]{BelegradekHu15} gives
$\lim_{R\to\infty} M_{U_q}(R)/\log R\le1$.
We may therefore apply the first part with $b=b_q$.
\end{proof}

\begin{proof}[Proof of Theorem~\ref{thm:total-curvature}]
Use the common plane coordinate from Lemma~\ref{lem:log-order} and write
$u=\log(h/g)=2(U_g-U_h)$.
To prove $h\le\Lambda g$, it suffices to show that
$v=(u-\log\Lambda)_+$ vanishes. The quartic bound $Q_h\le\Lambda Q_g$
gives $\Deltac_g u>0$ on $\{u>\log\Lambda\}$ by
\eqref{eq:scalar-comparison}. Lemma~\ref{lem:truncations} makes $v$
weakly subharmonic for $g$, hence also in the plane coordinate by
the distributional identity $\Delta_g v\,dA_g=\Delta_0v\,dA_0$.

Taking the positive part prevents us from simply subtracting the two
circular means. Instead, put $B=U_h+\tfrac12\log\Lambda$ and
$A=\max\{U_g,B\}$. Then $v/2=A-B$. The mass inequality $b_g\le b_h$
ensures that $M_A(R)=\max\{M_{U_g}(R),M_B(R)\}$ and $m_B(R)$
are both $b_h\log R+o(\log R)$ by \eqref{eq:mass-log-growth}. Thus
\[
 0\le\tfrac12 m_v(R)=m_A(R)-m_B(R)
       \le M_A(R)-m_B(R)=o(\log R).
\]
If the Riesz measure $\mu=(2\pi)^{-1}\Delta_0v$ had positive mass
on a disk $D_{R_0}=\{|z|<R_0\}$, Jensen's formula would give
\[
 m_v(R)-m_v(R_0)=\int_{R_0}^R\mu(D_t)\frac{dt}{t}
 \ge\mu(D_{R_0})\log(R/R_0),\qquad R>R_0,
\]
contrary to the preceding estimate. Thus $v$ is nonnegative and
harmonic on $\C$, hence constant. Lemma~\ref{lem:truncations} now gives
$v=0$, proving $h\le\Lambda g$.
If $b_g=b_h$ and also $\lambda Q_g\le Q_h$, the same upper comparison
applied to $Q_g\le\lambda^{-1} Q_h$ gives $g\le\lambda^{-1}h$.
\end{proof}

\begin{corollary}\label{cor:mass-identifies}
For complete realizations $g,h$ of the same positive quartic,
\[
 b_g=b_h\quad\Longleftrightarrow\quad g=h
 \quad\Longleftrightarrow\quad g,h\text{ are uniformly equivalent}.
\]
If $b_g<b_h$, then $h<g$ everywhere.
\end{corollary}
\begin{proof}
Equal masses give $g=h$ by Theorem~\ref{thm:total-curvature}
with $\lambda=\Lambda=1$. Uniform equivalence gives $g=h$ by
Proposition~\ref{prop:bounded-comparison}. The converses are immediate.
For $b_g<b_h$, Theorem~\ref{thm:total-curvature} gives $v=\log(g/h)\ge0$.
By \eqref{eq:scalar},
$\Deltac_h v=H_h\bigl(\int_0^1e^{-tv}\,dt\bigr)v$.
An interior zero would force $v\equiv0$ by the strong minimum
principle, contrary to the distinct masses.
\end{proof}

For a fixed quartic $P(z)|\xi|^4$, uniform equivalence means that
$U_g-U_h$ is bounded. Cheng--Ni's bounded-difference uniqueness
theorem for $K=-2P$ also gives equality in this case
\cite[Theorem~4.1]{ChengNi91}. Theorem~\ref{thm:total-curvature}
compares different quartics as well, using $Q_h\le\Lambda Q_g$ and
$b_g\le b_h$ to conclude $h\le\Lambda g$.

\begin{remark}\label{rem:curvature-atom}
Under the bound $Q_h\le\Lambda Q_g$ of Theorem~\ref{thm:total-curvature},
the sign of $b_h-b_g$ has a geometric interpretation
(cf.\ \cite[Theorems~2.8--2.9]{HulinTroyanov92}).
For $w=\tfrac12\log(h/(\Lambda g))$, the atomic part of its
distributional Laplacian at infinity is $2\pi(b_h-b_g)\delta_\infty$.
In the coordinate $\zeta=1/z$, \eqref{eq:mass-log-growth} bounds
$F_q(\zeta)=U_q(1/\zeta)+b_q\log|\zeta|$ from above near zero,
allowing a subharmonic extension across zero. Its circular mean is
$o(|\log r|)$ as $r\downarrow0$. By Jensen's formula this excludes
an atom at zero in $\Delta_0 F_q$. Thus in
$w=(b_h-b_g)\log|\zeta|+F_g-F_h-\tfrac12\log\Lambda$
only the explicit logarithm contributes to the atom.
Using $\Delta_0\log|\zeta|=2\pi\delta_0$ gives, for any smooth conformal
background $g_0$ on the sphere,
\[
 (\Delta_{g_0} w)\,dA_{g_0}
 =H_g\,dA_g-H_h\,dA_h+2\pi(b_h-b_g)\delta_\infty .
\]
On the set where $h>\Lambda g$, the quartic bound gives
$H_g\,dA_g-H_h\,dA_h\ge0$. The mass inequality $b_g\le b_h$
is exactly the condition that the atom at infinity be nonnegative.
\end{remark}

By Theorem~\ref{thm:total-curvature}, comparison at a common
decay exponent reduces to identifying the mass. Even when the
limit in \eqref{eq:actual-exponent} fails to exist, one of the two
limiting exponents may suffice.
For a complete metric $q$ of positive curvature, define its lower and
upper decay exponents by
\[
 p_q^-=\liminf_{x\to\infty} \sigma_q(x),\qquad
 p_q^+=\limsup_{x\to\infty} \sigma_q(x),\qquad
 \sigma_q(x)=\frac{-\log H_q(x)}{\log(1+r_q(x))}\quad(x\ne o).
\]

\begin{theorem}
\label{thm:oscillatory-comparison}
Let $g,h$ be complete conformal metrics on a noncompact Riemann
surface $M$, with positive Gaussian curvatures bounded above.
Suppose $\lambda Q_g\le Q_h\le\Lambda Q_g$ for some $0<\lambda\le\Lambda$.
If, for some finite $s\ne4$, either $p_g^-=p_h^-=s$ or
$p_g^+=p_h^+=s$, then
\[
 b_g=b_h,\qquad \lambda g\le h\le\Lambda g .
\]
In particular, $Q_g=Q_h$ implies $g=h$ under either exponent condition.
\end{theorem}

\begin{proof}
By Theorem~\ref{thm:total-curvature}, it suffices to show $b_g=b_h$.
In a common plane coordinate $z$ with $z(o)=0$, write $\rho=|z|$,
$ds_q^2=2e^{-2U_q}|dz|^2$ and $P_q=H_qe^{-4U_q}$ for $q=g,h$.
Since the curvatures are bounded above, the argument leading to
\eqref{eq:radial-bounds} gives $U_q/\log\rho\to b_q$ and
$\log(1+r_q)/\log\rho\to1-b_q$ without assuming that $p_q$ exists.
Both limits are uniform in angle. At $b_q=1$ the distance factor
tends to zero while $\sigma_q$ may be unbounded. We therefore keep
the product intact in the identity
\[
 -\frac{\log P_q}{\log\rho}
 =4\frac{U_q}{\log\rho}
  +\sigma_q\,\frac{\log(1+r_q)}{\log\rho}.
\]
Suppose first that $p_q^-=s$. For each $\varepsilon>0$ we have
$\sigma_q\ge s-\varepsilon$ eventually. The distance factor is
nonnegative for $\rho>1$, giving the lower bound
$4b_q+(1-b_q)(s-\varepsilon)$ for the lower limit on the left.
Let $\varepsilon\downarrow0$. The reverse bound follows along a sequence
with $\sigma_q\to s$, on which the left side tends to $4b_q+(1-b_q)s$.
For $p_q^+=s$, the eventual bound $\sigma_q\le s+\varepsilon$ and
a sequence approaching the upper limit give the reversed inequalities.
Writing $d_q^-$ and $d_q^+$ for the lower and upper limits of
$-\log P_q/\log\rho$, we have proved
\[
 p_q^-=s\ \Longrightarrow\ d_q^-=4b_q+(1-b_q)s,
 \qquad
 p_q^+=s\ \Longrightarrow\ d_q^+=4b_q+(1-b_q)s .
\]
In particular, at $b_q=1$ a finite $p_q^-$ gives $d_q^-=4$ even if
$p_q^+=+\infty$. The bounds on $P_h/P_g$ give
$\log(P_h/P_g)/\log\rho\to0$, so the corresponding limits for $g$ and
$h$ agree. This gives $(4-s)(b_h-b_g)=0$, hence $b_g=b_h$ for $s\ne4$.
Constant rescalings $h=cg$ preserve both decay exponents and satisfy
$Q_h=cQ_g$, proving sharpness.
\end{proof}

Appendix~\ref{app:models} gives a complete metric of bounded positive
curvature with $b_q=1$, $p_q^-=2$ and $p_q^+=+\infty$.

\subsection{The interval of total curvatures}\label{sec:mass-interval}

For a fixed smooth positive quartic $P(z)|\xi|^4$ on $\C$,
Corollary~\ref{cor:mass-identifies} gives at most one complete
realization of each mass. To prove Theorem~\ref{thm:realization}
it remains to show that every smaller positive mass occurs, that
the supremum is attained whenever the family is nonempty, and that
the parametrization is continuous in both directions.
Write $q_U=2e^{-2U}|dz|^2$ for the real metric.
The equation for realizing $P$ and the normalized mass of a solution are
\begin{equation}\label{eq:fixed-p-plane}
 \Delta_0U=2Pe^{2U},\qquad
 b(U)=\frac{1}{2\pi}\int_{\C}2Pe^{2U}\,dA_0 .
\end{equation}
Indeed, $|\partial_z|_{q_U}^2=e^{-2U}$ gives $H_{q_U}=P e^{4U}$ and
$H_{q_U}\,dA_{q_U}=2Pe^{2U}\,dA_0$, so $b_{q_U}=b(U)$.
We write $\mathcal M(P)$ for the complete realizations of this quartic
and $B_P$ for the supremum of their normalized total curvatures,
with $B_P=0$ when $\mathcal M(P)$ is empty.

We first allow masses above one and impose completeness only
after determining the range of the plane equation.
Let $\mathcal L(P)$ denote the entire solutions of
\eqref{eq:fixed-p-plane} with $U(z)\le C+L\log(2+|z|)$ for some
$C\in\R$ and $L\ge0$.
Each has finite mass by Lemma~\ref{lem:log-order}, and positivity of
$P$ makes the mass strictly positive. When this class is nonempty, set
$A_P=\sup_{U\in\mathcal L(P)}b(U)\in(0,\infty]$.

For a solution of mass $s$ in this class, the maximum and the mean
on $\partial D_R$ both grow with slope $s$ in $\log R$ by
\eqref{eq:mass-log-growth}. This suggests prescribing the constant
boundary value $s\log R$. How much of this slope survives as
the disks exhaust the plane?

\needspace{10\baselineskip}
\begin{proposition}\label{prop:disk-selector}
If $\mathcal L(P)\ne\varnothing$, the mass map is a homeomorphism,
for the $C^\infty_{\mathrm{loc}}$ topology, from $\mathcal L(P)$ onto
$(0,A_P]$ if $A_P<\infty$ and onto $(0,\infty)$ otherwise. Its inverse
$b\mapsto U_b$ is strictly increasing at every point.
For each finite $s>0$, the solutions of
\begin{equation}\label{eq:quartic-dirichlet}
 \Delta_0 V_{s,R}=2P e^{2V_{s,R}}\quad\text{in }D_R=\{|z|<R\},
 \qquad V_{s,R}=s\log R\quad\text{on }\partial D_R,\quad R>1,
\end{equation}
converge as $R\to\infty$ to $U_{\min\{s,A_P\}}$ locally smoothly if
$\mathcal L(P)\ne\varnothing$, and to $-\infty$ locally uniformly if
$\mathcal L(P)=\varnothing$.
\end{proposition}

\begin{proof}
The boundary value $s\log R$ gives an upper bound $s$ on the mass
of any entire limit. When $\mathcal L(P)$ is nonempty, a lower solution will force equality
for $s<A_P$. For $s\ge A_P$ we compare with solutions of all smaller
masses $t<A_P$.

\prooflead{Order and uniqueness.}
Let $U,V\in\mathcal L(P)$ with $b(U)\le b(V)$. Their
difference $w=U-V$ solves $\Delta_0w=cw$, where
$c=4P\int_0^1e^{2(V+tw)}\,dt>0$. By convex truncation $w_+$ is
weakly subharmonic, and \eqref{eq:mass-log-growth} gives
\[
 0\le m_{w_+}(R)\le\max\{M_{U}(R),M_{V}(R)\}-m_{V}(R)
                       =o(\log R).
\]
The Jensen argument in the proof of Theorem~\ref{thm:total-curvature} makes $w_+$
constant. A positive constant contradicts $\Delta_0w=cw$, leaving
$U\le V$. At equal mass we can interchange the solutions. At
distinct masses the strong maximum principle makes the order strict.

\prooflead{Disk solutions and their local limits.}
Fix $s>0$ and prescribe $s\log R$ on $\partial D_R$. For a smooth $\ell$ equal to
$\log|z|$ off $D_1$, the function $S_s=s\ell+C_s$ is an upper solution
independent of $R$. Indeed, it is harmonic off $D_1$, and choosing
$C_s\ge0$ large ensures $\Delta_0 S_s\le2Pe^{2S_s}$ on $\overline D_1$.
On each fixed $D_R$ take $L_R=|z|^2-C_R$, with $C_R$ large enough
that $L_R\le S_s$, $L_R\le s\log R$ on $\partial D_R$, and
$2Pe^{2L_R}\le4=\Delta_0L_R$. Start at $v_0=L_R$ and solve
\[
 (-\Delta_0+A)v_{j+1}=Av_j-2Pe^{2v_j},\qquad
 v_{j+1}|_{\partial D_R}=s\log R,\qquad A\ge\sup_{D_R}4Pe^{2S_s}.
\]
For $L_R\le v\le S_s$, the derivative of $Av-2Pe^{2v}$ with respect
to $v$ is $A-4Pe^{2v}\ge0$. Comparison gives
$L_R\le v_j\le v_{j+1}\le S_s$. On this fixed disk the right sides
are uniformly bounded. Subtracting the constant boundary value, we
obtain a uniform $W^{2,p}$ bound for $p>2$ by the Dirichlet estimate
\cite[\S9.6]{GilbargTrudinger01}, hence compactness in $C^1(\overline D_R)$.
The monotone limit solves
\eqref{eq:quartic-dirichlet} with the given boundary value.
The solution is smooth by interior regularity and unique by comparison.

The lower solution $L_R$ depends on $R$ and cannot rule out
local collapse as the disks expand. In the presence of the common upper bound $S_s$,
a lower bound at one point of a fixed compact set suffices for
local compactness, even if the point varies with $R$. Suppose
$R_j\to\infty$ and $V_j=V_{s,R_j}$ stays bounded below at points $z_j$
in a fixed compact set. Take a disk $D_T$ containing this set and any
other given compact set in its interior. For all large $j$,
$0\le2Pe^{2V_j}\le M_T:=\max_{\overline D_T}2Pe^{2S_s}$.
On $D_T$ write $V_j=w_j+h_j$, where $\Delta_0 w_j=2Pe^{2V_j}$,
$w_j|_{\partial D_T}=0$, and $h_j$ is harmonic. Comparison gives
$M_T(|z|^2-T^2)/4\le w_j\le0$. Thus $h_j$ has a common upper
bound $C_T-1$ and $h_j(z_j)\ge V_j(z_j)$. Harnack's inequality
for $C_T-h_j$ bounds $h_j$ below on the other compact set as well
\cite[\S2.3]{GilbargTrudinger01}. Interior $W^{2,p}$ estimates,
Sobolev embedding and Schauder estimates now give a locally smoothly
convergent subsequence \cite[\S\S6.1, 9.5]{GilbargTrudinger01}.
Its limit solves \eqref{eq:fixed-p-plane} and is bounded above by $S_s$.
Thus any sequence failing to tend locally uniformly to $-\infty$
has a subsequence converging to an element of $\mathcal L(P)$.
In particular, if $\mathcal L(P)$ is empty, $V_{s,R}\to-\infty$ locally uniformly.

\prooflead{Realizing an interior mass.}
Assume henceforth that $\mathcal L(P)$ is nonempty. For $0<s<A_P$,
choose $U_0\in\mathcal L(P)$ of mass $b_0>s$.
By \eqref{eq:mass-log-growth}, the upper bound $V_{s,R}\le S_s$ gives
$b(V)\le s$ for any entire limit $V$. To attain $s$ and prevent collapse
to $-\infty$, we seek a lower solution $L$ with $m_L(R)/\log R\to s$.
The limit $m_{U_0}(R)/\log R\to b_0$ suggests subtracting a logarithmic
potential of normalized mass $d=b_0-s$.

\needspace{5\baselineskip}
Cheng and Ni used the potential of the full curvature density to
determine logarithmic growth under decay hypotheses
\cite[(4.5)--(4.6), pp.~731--732]{ChengNi91}. In a Neumann problem
with infinite curvature mass, Hulin and Troyanov
\cite[proof of Proposition~3.4, Case~2, p.~290]{HulinTroyanov92}
chose a compactly supported correction bounded above by half the
curvature density. Here $F=2Pe^{2U_0}$ has finite normalized mass
$b_0$, and the mass $d=b_0-s$ to be removed can exceed $b_0/2$.
For the lower-solution inequality it suffices to retain a positive
fraction of $F$ everywhere, however small that fraction may be.

As $(2\pi)^{-1}\int_\C F\,dA_0=b_0>d$, choose a smooth compactly
supported $0\le\chi\le1$ with $m=(2\pi)^{-1}\int_\C\chi F\,dA_0>d$.
Then $(d/m)\chi F$ has normalized mass $d$ and is bounded by $(d/m)F$.
Take the planar logarithmic potential of $(d/m)\chi F$
\cite[(4.1)--(4.2), Lemma~4.2]{GilbargTrudinger01},
\[
 W(z)=\frac{d}{2\pi m}\int_{\C}\log|z-y|\,\chi(y)F(y)\,dA_0(y)+C .
\]
The distributional identity $\Delta_0\log|z-y|=2\pi\delta_y$ gives
$\Delta_0W=(d/m)\chi F$. As $|z|\to\infty$,
$\log|z-y|=\log|z|+O(|z|^{-1})$ uniformly for $y$ in this fixed support,
giving $W(z)=d\log|z|+C+O(|z|^{-1})$. Thus $L=U_0-W$ satisfies
$m_L(R)/\log R\to b_0-d=s$.

The smooth potential tends to $+\infty$ at infinity and hence has
a finite minimum. As $m>d$, we can increase $C$ until
$e^{-2W}\le1-d/m$ on $\C$. We then have
\[
 \Delta_0L=F\bigl(1-(d/m)\chi\bigr)
 \ge (1-d/m)F\ge Fe^{-2W}=2Pe^{2L}.
\]
On $\partial D_R$, \eqref{eq:mass-log-growth} and the expansion of $W$
give $L\le s\log R+M_{U_0}(1)-C+O(R^{-1})$. A further increase of
$C$ ensures $L\le s\log R$ on all sufficiently large circles.
Comparison yields $L\le V_{s,R}\le S_s$ on $D_R$. The lower bound
precludes collapse, giving a locally smooth subsequential limit $V$
along any sequence $R\to\infty$. First pass to the limit on each
fixed circle $|z|=r$. Then take circular means in $L\le V\le S_s$
and let $r\to\infty$ to get
\[
 s=b_0-d=\lim_{r\to\infty}\frac{m_L(r)}{\log r}
 \le b(V)\le\lim_{r\to\infty}\frac{m_{S_s}(r)}{\log r}=s ,
\]
where $b(V)=\lim_{r\to\infty}m_V(r)/\log r$ by \eqref{eq:mass-log-growth}.
Uniqueness at mass $s$ gives $V_{s,R}\to U_s$ locally smoothly.
This covers every finite $s$ when $A_P=\infty$.

\prooflead{Attaining a finite endpoint.}
Suppose $A_P<\infty$ and $s\ge A_P$. For each $0<t<A_P$ the
solution $U_t$ just constructed satisfies
$U_t\le M_{U_t}(1)+t\log R\le s\log R$ on $\partial D_R$ for all
large $R$. By comparison, $U_t\le V_{s,R}$ on $D_R$. Fixing just one
$t$ gives local smooth precompactness by the disk estimates.
Fix a convergent subsequence with limit $V\in\mathcal L(P)$.
For each $0<t<A_P$ the comparison holds eventually along this same
subsequence, although the threshold radius may depend on $t$.
Thus $U_t\le V$ for every such $t$. Integrating $2Pe^{2U_t}\le2Pe^{2V}$ on the
plane and using the definition of $A_P$ yields
\[
 t\le b(V)\le A_P\qquad(0<t<A_P).
\]
Letting $t\uparrow A_P$ forces $b(V)=A_P$. Uniqueness identifies
every subsequential limit with $U_{A_P}$. By local precompactness,
$V_{s,R}\to U_{A_P}$ locally smoothly for every $s\ge A_P$.

\prooflead{Continuity in both directions.}
Let $b_j\to b$ in the mass interval. Choose an attained finite mass
$c>b$, or take $c=b$ at a finite upper endpoint. Eventually
$U_{b/2}\le U_{b_j}\le U_c$. Interior estimates give local smooth
precompactness, and the upper bound places all limits in $\mathcal L(P)$. Along each
convergent subsequence, $2Pe^{2U_c}\in L^1(\C)$ dominates the
densities on the whole plane. Dominated convergence gives mass $b$
for the limit. Uniqueness now yields $U_{b_j}\to U_b$ locally smoothly.

Conversely, suppose $U_{b_j}\to U_b$ locally smoothly. For any masses
$a<b<c$ in the interval, strict order at the origin gives
$U_a(0)<U_{b_j}(0)<U_c(0)$ for all sufficiently large $j$, whence
$a<b_j<c$. Letting $a\uparrow b$ and $c\downarrow b$ proves $b_j\to b$.
At a finite upper endpoint only the lower comparison is needed.
\end{proof}

\needspace{7\baselineskip}
\begin{proof}[Proof of Theorem~\ref{thm:realization}]
It remains to identify the complete metrics in
Proposition~\ref{prop:disk-selector}. If $U\in\mathcal L(P)$ and $b=b(U)\le1$,
\eqref{eq:mass-log-growth} gives $e^{-U(z)}\ge e^{-M_U(1)}|z|^{-b}$
for $|z|\ge1$. Take the tail $\gamma$ of any escaping curve outside
$D_1$, starting at radius $r_0$. With $r=|z|$ and
$c=\sqrt{2}\,e^{-M_U(1)}$, radial variation gives
\[
 \int_\gamma ds_{q_U}\ge c\int_\gamma r^{-b}|dr|
                 \ge c\int_{r_0}^{\infty}r^{-b}\,dr=\infty ,
\]
including $b=1$. Conversely, completeness implies
$U\in\mathcal L(P)$ and $0<b(U)\le1$ by Lemma~\ref{lem:log-order}.
The complete realizations thus correspond exactly to the masses
$b\le1$ in Proposition~\ref{prop:disk-selector}. In particular,
$\mathcal M(P)$ and $\mathcal L(P)$ are empty together, and otherwise
$B_P=\min\{1,A_P\}$.
The change of variables $U\mapsto q_U=2e^{-2U}|dz|^2$ preserves local
smooth convergence in both directions and reverses the pointwise order.
Restricting the proposition to these masses proves the theorem.
\end{proof}

Suppose $\mathcal M(P)\ne\varnothing$. Define the asymptotic area ratio by
\begin{equation}\label{eq:area-ratio}
 A_q:=\lim_{R\to\infty}\frac{\operatorname{Area}_q(B_q(o,R))}{\pi R^2}=1-b_q.
\end{equation}
Shiohama's area growth formula~\cite[Theorem~2.3]{DillenKuehnel05}
justifies the identity, and $A_q$ gives an increasing parametrization of the complete realizations by
$[1-B_P,1)$. At the open endpoint
$U_b\to-\infty$ locally uniformly as $b\downarrow0$.
Indeed, any fixed $U_c$ bounds the potentials from above for small $b$.
If local uniform divergence failed, local compactness as in
Proposition~\ref{prop:disk-selector} would give a smooth limit along
some $b_j\to0$. Its positive density would have integral at most
$\lim_j2\pi b_j=0$ on each disk. Thus the metric coefficients
tend to infinity locally uniformly.

The smallest metric $q_{B_P}$ can be recovered without knowing $B_P$.
By Proposition~\ref{prop:disk-selector}, the boundary value $\log R$
in \eqref{eq:quartic-dirichlet} selects $U_{\min\{1,A_P\}}=U_{B_P}$,
even when $B_P<1$. The same boundary values work for every $P$,
so the disk problem also compares the endpoints of different quartics.

\begin{corollary}\label{cor:coefficient-endpoints}
The class $\mathcal M(P)$ is nonempty if and only if
$\limsup_{R\to\infty} V_{1,R}(0)>-\infty$.
For smooth positive coefficients $P_1\le P_2$ one has
$B_{P_1}\ge B_{P_2}$, and $B_{cP}=B_P$ for $c>0$.
In particular, coefficients which are comparable outside a compact
set have the same mass interval.
\end{corollary}
\begin{proof}
For $s=1$, Proposition~\ref{prop:disk-selector} gives convergence
to the potential of mass $B_P$ in the nonempty case and local
uniform convergence to $-\infty$ otherwise. This proves the criterion.
For $P_1\le P_2$, the disk solution for $P_2$ is a lower solution for
$P_1$. With the coefficient indicated by a superscript, comparison at
the common boundary value $\log R$ gives $V^{P_2}_{1,R}\le V^{P_1}_{1,R}$.
If $\mathcal M(P_2)$ is nonempty, the criterion gives
$\mathcal M(P_1)\ne\varnothing$. Letting $R\to\infty$ preserves the
order of the two endpoint potentials. Their circular means divided by
$\log r$ tend to their respective masses by \eqref{eq:mass-log-growth},
giving $B_{P_2}\le B_{P_1}$. The inequality also holds when $B_{P_2}=0$.
Replacing $P$ by $cP$ takes $U$ to $U-\tfrac12\log c$, preserving
mass and completeness. Since the coefficients are positive and continuous, comparability
off a compact set extends to the whole plane. Monotonicity and scaling
then give equal endpoints.
\end{proof}

\needspace{16\baselineskip}
\section{The mass endpoint and the classical index}\label{sec:classical}

\subsection{When the classical index determines the endpoint}\label{sec:power-coefficient}

By Corollary~\ref{cor:coefficient-endpoints}, replacing $P$ by a coefficient
comparable to it at infinity preserves $B_P$. The same is true of
the integrability index introduced by Cheng and Ni~\cite{ChengNiII91},
\[
 a=\alpha_1(-2P)
 =\sup\left\{s\in\R:\int_{\C}2P(z)(1+|z|^2)^s\,dA_0<\infty\right\},
 \qquad \sup\varnothing=-\infty .
\]
We first compute both quantities when $P$ has a Euclidean power order.
By \eqref{eq:pointwise-coefficient}, a complete realization with finite
$p_q$ has $P(z)=|z|^{-d+o(1)}$ with
$d=4b_q+(1-b_q)p_q$. Prescribing $d$ in turn determines the mass
interval and the exponent at each mass $b<1$ in that interval.

\begin{proposition}\label{prop:power-coefficient}
Suppose $P(z)=|z|^{-d+o(1)}$ as $|z|\to\infty$, with $d\in\R$
and the error uniform on circles. There is no complete realization
for $d\le2$. For $d>2$ one has
\[
 B_P=\min\{1,(d-2)/2\}.
\]
For every $0<b<B_P$, the corresponding metric $q_b$ has finite
intrinsic exponent satisfying
\begin{equation}\label{eq:power-mass-exponent}
                  (p_{q_b}-4)(1-b)=d-4 .
\end{equation}
If $2<d<4$, the endpoint metric also satisfies
\eqref{eq:power-mass-exponent}, with $p_{q_{B_P}}=2$.
\end{proposition}
\begin{proof}
\prooflead{The mass bound.}
Write $\rho=|z|$ and let $m_f(\rho)$ denote the angular mean of $f$
on $|z|=\rho$. For fixed $s\in\R$, polar integration gives
\[
 \frac1{2\pi}\int_{\C}2P(z)(1+|z|^2)^s\,dA_0
 =\int_0^\infty \rho(1+\rho^2)^s m_{2P}(\rho)\,d\rho .
\]
By uniformity on circles, the integrand on the right is
$\rho^{1+2s-d+o(1)}$ at infinity. The integral converges if $2s<d-2$
and diverges if $2s>d-2$. Thus $a=\alpha_1(-2P)=(d-2)/2$,
regardless of convergence at equality.

Now take $U\in\mathcal L(P)$ of mass $b$. We know the growth of
$m_U$ from \eqref{eq:mass-log-growth}, but the mass involves $Pe^{2U}$.
On each circle Jensen's inequality gives
\[
 m_{2Pe^{2U}}(\rho)\ge
 2\exp\!\bigl(m_{\log P}(\rho)+2m_U(\rho)\bigr).
\]
For each $s<b$, choose $R_s$ so that $m_U(\rho)\ge s\log\rho$
for $\rho\ge R_s$. Substitution and integration against $\rho\,d\rho$ give
\begin{equation}\label{eq:geometric-moment}
 2\int_{R_s}^{\infty}\rho^{1+2s}\exp(m_{\log P}(\rho))\,d\rho
 \le \int_{R_s}^{\infty}\rho\,m_{2Pe^{2U}}(\rho)\,d\rho\le b .
\end{equation}
This estimate holds for any smooth $P>0$. Here the power order of $P$
gives $\exp(m_{\log P}(\rho))=\rho^{-d+o(1)}$.
If $b>a$, choosing $a<s<b$ makes the first integral diverge.
Thus $0<b\le a$, which excludes complete realizations for $d\le2$.

\prooflead{Realizing the interior masses.}
Suppose $d>2$ and fix $0<b<a$. We seek a lower solution with growth
$b\log\rho+O(1)$ for the disk problem \eqref{eq:quartic-dirichlet}
with boundary value $b\log R$. At this growth rate the right-hand
side of \eqref{eq:fixed-p-plane} is $\rho^{2b-d+o(1)}$. The gap
$d-2b>2$ leaves room for an integrable Laplacian that decays more
slowly. Fix $0<\delta<d-2b-2$ and let $W$ be the smooth radial function
with $W(0)=0$ and $\Delta_0W=b\delta(1+\rho^2)^{-1-\delta/2}$.
The radial equation gives
\[
 \rho W'(\rho)=\frac1{2\pi}\int_{D_\rho}\Delta_0W\,dA_0
 =b\bigl[1-(1+\rho^2)^{-\delta/2}\bigr]\longrightarrow b .
\]
Thus $W'(\rho)/\rho$ extends smoothly in $\rho^2$ at zero and
$W'(\rho)-b/\rho=O(\rho^{-1-\delta})$ at infinity. Integration gives
$W(\rho)=b\log\rho+O(1)$, and hence
\[
 \frac{2Pe^{2W}}{\Delta_0W}
 =\rho^{2+\delta+2b-d+o(1)}\longrightarrow0 .
\]
The quotient is therefore bounded on $\C$. Replacing $W$ by $W-C$
multiplies the quotient by $e^{-2C}$ and leaves the Laplacian unchanged.
Since $W-b\log\rho$ is bounded at infinity, we can choose $C$ so that
$L=W-C$ satisfies both
\[
 \Delta_0L\ge 2Pe^{2L}\quad\text{on }\C,\qquad
 L\le b\log R\quad\text{on }\partial D_R
 \quad\text{for all sufficiently large }R .
\]
Comparison gives $L\le V_{b,R}$ on $D_R$, ruling out local uniform
divergence to $-\infty$. By Proposition~\ref{prop:disk-selector},
$\mathcal L(P)$ is nonempty and $V_{b,R}$ converges locally smoothly
to $U=U_{\min\{b,A_P\}}\ge L$. Taking circular means and using
\eqref{eq:mass-log-growth} gives
\[
 b=\lim_{\rho\to\infty}\frac{m_L(\rho)}{\log\rho}
 \le b(U)=\min\{b,A_P\}\le b .
\]
Thus $U=U_b$. The lower bound $L=b\log\rho+O(1)$ and the upper
bound in \eqref{eq:mass-log-growth} imply $U_b=b\log\rho+O(1)$ uniformly
in angle.

\prooflead{The endpoint and the intrinsic exponent.}
The upper bound and the existence of $U_b$ for every $0<b<a$
give $A_P=a$.
Proposition~\ref{prop:disk-selector} supplies $U_a$, and
Theorem~\ref{thm:realization} gives $B_P=\min\{1,a\}$.
At $b=a$ the equality $d-2b=2$ leaves no room for a positive
$\delta$ in the construction above. We can still bound $U_a$ from below by
each $U_t$ with $0<t<a$. Together with \eqref{eq:mass-log-growth},
this gives
\[
 t\log\rho-C_t\le U_t(z)\le U_a(z)\le a\log\rho+C
 \qquad(\rho\ge1).
\]
Divide by $\log\rho$, let $\rho\to\infty$, and then let $t\uparrow a$.
This proves $U_a/\log\rho\to a$ uniformly in angle. We now have
$U_b/\log\rho\to b$ for each fixed $0<b\le a$.

Take $0<b\le B_P$ with $b<1$ and write $r_b(z)=d_{q_b}(0,z)$.
For $0<\varepsilon<1-b$, evaluating the integrals in
\eqref{eq:radial-bounds} gives, uniformly in angle,
\[
 c_\varepsilon\rho^{1-b-\varepsilon}\le r_b(z)\le
 C_\varepsilon\rho^{1-b+\varepsilon}\qquad(\rho\ge 2).
\]
It follows on letting $\varepsilon\downarrow0$ that
$\log(1+r_b)/\log\rho\to1-b$. Recalling $H_{q_b}=Pe^{4U_b}$, we obtain
\[
 \frac{-\log H_{q_b}(z)}{\log(1+r_b(z))}
 =\frac{d-4b+o(1)}{1-b+o(1)}
 \longrightarrow \frac{d-4b}{1-b}.
\]
This proves \eqref{eq:power-mass-exponent}. For $2<d<4$, taking
$b=B_P=(d-2)/2<1$ gives $p_{q_{B_P}}=2$.
\end{proof}

For $b<1$ and $d\ne4$, \eqref{eq:power-mass-exponent} recovers the mass
from $p=p_{q_b}$ by $b=(p-d)/(p-4)$. Corollary~\ref{cor:full-window}
uses this formula to select the realizations with prescribed exponents.
As $b$ increases, the exponent decreases from $d$ to $2$ if $2<d<4$
and increases from $d$ to infinity if $d>4$.

At $b=1$ we cannot divide by $1-b$. If $d>4$, then $1<a$,
so the interior estimate gives $U_1=\log\rho+O(1)$. Thus
$r_1\asymp\log\rho$ and $H_{q_1}=\rho^{4-d+o(1)}$, and the quotient
in \eqref{eq:actual-exponent} tends to $+\infty$.
If $d=4$, every $0<b<1$ gives $p_{q_b}=4$. The decay at mass one
depends on finer information about $P$. For the quartic used in the
proof of Theorem~\ref{thm:full-endpoint}, Proposition~\ref{prop:radial-endpoint}
gives $p_{q_1}=\max\{2,\alpha\}$ for all $\alpha,\beta\in\R$.

\needspace{8\baselineskip}
\noindent\prooflead{The classical branch.}
How much of Proposition~\ref{prop:power-coefficient} follows from
the classical prescribed curvature problem? For a fixed quartic,
$H_q=Pe^{4U}$ varies with $U$. The quartic fixes the Gaussian
curvature of the auxiliary metric
$\widetilde q=e^{2U}|dz|^2$, since $K=-e^{-2U}\Delta_0U=-2P$ by
\eqref{eq:fixed-p-plane}.
The identity
\[
 H_q\,dA_q=\Delta_0U\,dA_0=-K\,dA_{\widetilde q}
\]
gives total curvatures $2\pi b$ for $q$ and $-2\pi b$ for $\widetilde q$.
By Cheng and Lin \cite[Theorem~1.4, p.~206]{ChengLin00},
$U\in\mathcal L(P)$ exactly when $\widetilde q$ is complete with finite
total curvature. The proof of Theorem~\ref{thm:realization} therefore gives
\begin{equation}\label{eq:reciprocal-completeness}
 q\text{ is complete}
 \quad\Longleftrightarrow\quad
 \widetilde q\text{ is complete and }0<b\le1 .
\end{equation}

We can now recover the mass range in Proposition~\ref{prop:power-coefficient}
from the classical theory. The assumption $P(z)=|z|^{-d+o(1)}$
gives the polynomial upper bound
$|K(z)|\le|z|^m$ near infinity for any $m>|d|$.
Under this bound, Cheng and Lin \cite[Lemma~3.1, pp.~217--218]{ChengLin00}
deduced $b\le a$ for all $U\in\mathcal L(P)$ from their potential
estimate \cite[Theorem~1.1]{ChengLin97}. With the same growth
hypothesis, Cheng and Ni \cite{ChengNiII91} obtained
$U_b=b\log\rho+O(1)$ for $0<b<a$ (see \cite[Theorem~A]{ChengLin00}).
At a finite positive endpoint, Cheng and Lin
\cite[Theorem~1.3 and Lemma~3.1]{ChengLin00} give existence and
$U_a/\log\rho\to a$. For $b<1$ the conversion to intrinsic distance at the end of
the proof above now gives \eqref{eq:power-mass-exponent}.

\noindent\prooflead{Beyond power decay.}
The polynomial bound is unnecessary for existence on the classical branch.
For arbitrary $P$ with $a>0$, Cheng and Lin
\cite[Theorems~1.1 and~1.3, pp.~205--206]{ChengLin00} give a unique
complete auxiliary metric of curvature $K$ and total curvature
$-2\pi b$ for each finite $0<b\le a$. A finite endpoint is attained
even if the defining integral diverges at $s=a$.
By \eqref{eq:reciprocal-completeness},
\[
 B_P=1\quad(a\ge1),\qquad a\le B_P\le1\quad(0<a<1).
\]
For $0<a<1$, the issue is whether any complete realization can have
mass $b>a$. The polynomial upper bound rules this out.
Cheng and Lin \cite[Theorem~4.1, pp.~224--225]{ChengLin00} give
another sufficient condition,
\[
 \alpha_1(K_m)=\alpha_1(K),\qquad
 K_m(\rho)=\max_{|z|=\rho} K(z)=-2\min_{|z|=\rho}P(z).
\]
This condition holds for every radial $P$. The mass bound in this
case also follows directly from \eqref{eq:geometric-moment}. Since
$\exp(m_{\log P}(\rho))\ge\min_{|z|=\rho}P(z)$, every
$U\in\mathcal L(P)$ of mass $b$ satisfies $b\le\alpha_1(K_m)$.
Under either hypothesis $\mathcal L(P)$ is empty if $a\le0$
and $A_P=a$ if $a>0$.

How can $B_P$ exceed $a$? The index $a$ tests the circular arithmetic
mean $m_P$, whereas \eqref{eq:geometric-moment} uses the geometric mean
$\exp(m_{\log P})$. The two means have the same power order in
Proposition~\ref{prop:power-coefficient}. Peaks on short arcs can
raise the arithmetic mean with little effect on the geometric mean.

\needspace{12\baselineskip}
\subsection{Different mass endpoints at the same classical index}\label{sec:spikes}

Fix $0<\tau<1$. For $P_{\mathrm{reg}}(z)=(1+|z|^2)^{-1-\tau}$,
Proposition~\ref{prop:power-coefficient} with $d=2+2\tau$ gives
$\alpha_1(-2P_{\mathrm{reg}})=B_{P_{\mathrm{reg}}}=\tau$.
We now keep this index and realize the largest possible mass.

\begin{proposition}\label{prop:spike-endpoint}
For every $0<\tau<1$ there is a smooth $P>0$ on $\C$ such that
\begin{equation}\label{eq:spike-index}
                         \alpha_1(-2P)=\tau,\qquad B_P=1 .
\end{equation}
\end{proposition}
\begin{proof}
\prooflead{Prescribing the mass.}
We choose the normalized curvature density $f$ first, take its
logarithmic potential $U$, and recover $P=\pi f e^{-2U}$.
The difficulty is to keep $U$ bounded on the peaks so that the
weighted moments of $P$ there have the same order as those of $f$.

\needspace{6\baselineskip}
Place a bump of mass $m_n=c_\tau R_n^{-2\tau}$ at $R_n=8^n$,
with $\sum_{n\ge1}m_n=1/2$. In the ordinary logarithmic potential,
the remaining mass contributes $(1-m_n)\log R_n+O(1)$ near $R_n$,
as verified below. A bump of radius $\rho_n$ contributes
$m_n\log\rho_n+O(m_n)$ on its support. We therefore set
$\rho_n=R_n^{-1/m_n}$ so that $m_n\log\rho_n=-\log R_n$.
Take a nonnegative
$\varphi\in C^\infty_c(D(0,1))$ of integral one and put
\[
 f_n(z)=m_n\rho_n^{-2}\varphi((z-R_n)/\rho_n),\qquad
 f(z)=\frac{e^{-|z|^2}}{2\pi}+\sum_{n\ge1}f_n(z).
\]
The disks $D_n=D(R_n,\rho_n)$ are disjoint and escape to infinity.
Thus $f$ is a smooth positive probability density. Since
$\sum_n m_n\log R_n<\infty$, the constant
$C_f=\int_{\C}\log\max(1,|y|)f(y)\,dA_0(y)$ is finite. Set
\[
 U(z)=\int_{\C}\log|z-y|\,f(y)\,dA_0(y)-C_f,
 \qquad P=\pi f e^{-2U}.
\]
The identity
$\Delta_0\log|z-y|=2\pi\delta_y$ and elliptic regularity give a
smooth $U$ with
\[
 2Pe^{2U}=\Delta_0U=2\pi f,\qquad b(U)=1,\qquad
 U(z)\le\log(1+|z|).
\]
The last bound follows from $|z-y|\le(1+|z|)\max(1,|y|)$.
Thus $ds_q\ge\sqrt{2}\,|dz|/(1+|z|)$ for $q=2e^{-2U}|dz|^2$.
Every escaping curve has infinite length, so $B_P=1$.

\prooflead{Controlling the potential on each bump.}
To read the moments of $P$ from those of $f$, we estimate $e^{-2U}$.
We absorb the fixed constant $C_f$ into the error terms.
For $|z-R_n|\le1$, the Gaussian term
contributes $\tfrac12\log R_n+O(1)$. Indeed, its angular mean kernel
is $\log\max\{|z|,|y|\}$, its mass is $1/2$, and its logarithmic
moment is finite.
For $j\ne n$, the spacing $R_{j+1}=8R_j$ gives
$|z-y|\asymp\max(R_j,R_n)$ for $y\in\operatorname{supp} f_j$,
with absolute comparison constants. For $j>n$, the excess over
$\log R_n$ contributes
\[
 \sum_{j>n}m_j\log(R_j/R_n)
 =m_n\log 8\sum_{k\ge1} k\,8^{-2\tau k}=O_\tau(m_n).
\]
The errors in replacing $\log|z-y|$ by $\log\max(R_j,R_n)$ sum to
$O(\sum_{j\ne n}m_j)=O(1)$. Thus the Gaussian and all other bumps together contribute
$(1-m_n)\log R_n+O(1)$. For the $n$th bump put
$L(w)=\int_{\C}\log|w-y|\varphi(y)\,dA_0(y)$. Rescaling its support
and using $m_n\log\rho_n=-\log R_n$ gives
\[
 \begin{aligned}
 U(z)&=(1-m_n)\log R_n+m_n\log\rho_n
                   +m_nL((z-R_n)/\rho_n)+O(1)\\
     &=-m_n\log R_n+m_nL((z-R_n)/\rho_n)+O(1).
 \end{aligned}
\]
The error is uniform in $n$ and $|z-R_n|\le1$. Continuity of $L$
and the expansion $L(w)=\log|w|+o(1)$ at infinity give
$\sup_{|w|\le1}|L(w)|<\infty$ and $\inf_{\C}L>-\infty$.
These two bounds and $\sup_n m_n\log R_n<\infty$ give, respectively,
$|U|\le C$ on $D(R_n,\rho_n)$ and $U\ge-C$ on $D(R_n,1)$ with
the same $C$ for all $n$. Outside the latter disks the distance to every bump
is at least $1-\sup_n\rho_n>0$. The Gaussian potential is also bounded
below, so $\inf_{\C}U>-\infty$.

\prooflead{Computing the index.}
The global lower bound on $U$ gives finite moments of every order for
the Gaussian part of $2P$. On each bump, $e^{-2U}$ is bounded above
and below by positive constants and $|z|\asymp R_n$. Thus, for each
fixed $s\in\R$,
\[
 \int_{\C}2\pi f_n(z)e^{-2U(z)}(1+|z|^2)^s\,dA_0
       \asymp m_nR_n^{2s}=c_\tau 8^{2n(s-\tau)}
\]
with constants independent of $n$. The series converges exactly for
$s<\tau$ and its terms stay bounded below at $s=\tau$. This proves
$\alpha_1(-2P)=\tau$ and completes \eqref{eq:spike-index}.
\end{proof}

\needspace{4\baselineskip}
Write $P_{\mathrm{spike}}$ for this coefficient.
Chen--Ye--Zhou \cite[Theorem~1.2(ii)]{ChenYeZhou20} used shrinking
bumps to make the bounded remainder $U-b\log\rho$ oscillate on the
classical branch. Here the radii keep $U$ bounded on the bumps, so the $m_n$ determine
$a$ even at mass one.

Both the polynomial bound and the condition $\alpha_1(K_m)=\alpha_1(K)$
fail for $K=-2P_{\mathrm{spike}}$. At a maximum point $z_n$
of $f_n$, the bound on $U$ gives
$P_{\mathrm{spike}}(z_n)\ge c m_n\rho_n^{-2}
=c c_\tau R_n^{2/m_n-2\tau}$, which eventually exceeds every fixed
power of $R_n$. On the negative real axis only the Gaussian contributes
to $f$. Since $U$ is bounded below, $P_{\mathrm{spike}}(-r)\le C e^{-r^2}$
for all $r>0$. Hence
\[
 |K_m(r)|=2\min_{|z|=r}P_{\mathrm{spike}}(z)
 \le 2P_{\mathrm{spike}}(-r)\le 2C e^{-r^2}.
\]
Thus the polynomial upper bound fails, and the circular envelope has
index $+\infty$ although $K$ itself has index $\tau$.

For the two coefficients of index $\tau$, Theorem~\ref{thm:realization}
gives the full mass intervals
\[
 \{b_q:q\in\mathcal M(P_{\rm reg})\}=(0,\tau],
 \qquad
 \{b_q:q\in\mathcal M(P_{\rm spike})\}=(0,1].
\]
The peaks of $P_{\rm spike}$ force unbounded curvature at every mass.
Indeed, $P_{\rm spike}(z_n)$ grows faster than any power of $R_n$,
so it suffices to bound the loss in $e^{4U_b(z_n)}$ by a fixed power of $R_n$. Let $U_1$ be the potential constructed in
Proposition~\ref{prop:spike-endpoint}. For $0<b<1$, apply the lower-solution construction
in the proof of Proposition~\ref{prop:disk-selector} with initial
potential $U_1$ and target mass $b$. This gives
\[
 U_b(z)\ge U_1(z)-(1-b)\log|z|-C_b
 \qquad (|z|\ \text{large}).
\]
The same bound holds for $b=1$. Since $\inf_\C U_1>-\infty$,
we have $e^{U_b(z)}\ge c_b|z|^{b-1}$ near infinity.
At the peak points $z_n$
chosen above, $|z_n|\sim R_n$ and
\[
 H_{q_b}(z_n)=P_{\mathrm{spike}}(z_n)e^{4U_b(z_n)}
 \ge c'_b R_n^{\,2/m_n-2\tau-4(1-b)}\longrightarrow\infty .
\]
Thus no complete realization of $P_{\mathrm{spike}}$ has a finite
intrinsic decay exponent. Such an exponent would be at least two
and would force the curvature to tend to zero.

Cheng and Lin \cite[Theorem~1.8(ii), p.~208]{ChengLin00} also found
solutions beyond the classical branch. For their radial $K_2\le0$,
$\alpha_1(K_2)$ is positive and finite. An interval of initial values
$U(0)$ above that of the endpoint solution gives entire radial solutions
of total curvature $-\infty$. Since $(\rho U')'=-\rho K_2e^{2U}\ge0$,
we have $U\ge U(0)$, so the auxiliary metric is complete. Radial
integration gives $\rho U'(\rho)\to\infty$, hence
$U(\rho)\ge2\log\rho-C$ near infinity. The metric $2e^{-2U}|dz|^2$
therefore has finite radial length to infinity.

For $P_{\mathrm{spike}}$ and each $b\in(\tau,1]$, by \eqref{eq:reciprocal-completeness} both $q_b$ and
$\widetilde q_b$ are complete, with finite total curvatures
$2\pi b$ and $-2\pi b$, respectively.

\medskip
\noindent\prooflead{The truncated index.}
A polynomial cap on the peaks restores the classical mass bound.
Since decreasing $P$ can only increase $B_P$, such a cap gives
an upper bound for the original endpoint.
Write $w=1+|z|^2$. Following Cheng and Lin~\cite[p.~207]{ChengLin00}, set
\[
 K_N=\max\{K,-w^N\},\qquad
 \alpha_1^*=\lim_{N\to\infty}\alpha_1(K_N).
\]
By \cite[Lemma~3.2, pp.~218--219]{ChengLin00}, if $a>0$ and a
finite-mass solution dominates a member of the Cheng--Lin branch of
mass $\beta\in(0,a)$, then its mass is at most $\alpha_1^*$.

For any $K=-2P$ with $\mathcal M(P)\ne\varnothing$, a smooth truncation
gives $B_P\le\alpha_1^*$ without assuming $a>0$.
Put $2P_N=2Pw^N/(2P+w^N)$. Then $\tfrac12|K_N|\le2P_N\le|K_N|$
and $P_N\le P$. Since $2P_N\le w^N$, Corollary~\ref{cor:coefficient-endpoints}
and \cite[Lemma~3.1]{ChengLin00} yield
\[
 0<B_P\le B_{P_N}\le\alpha_1(-2P_N)=\alpha_1(K_N).
\]
The bound follows on letting $N\to\infty$.

For $P_{\mathrm{spike}}$ every classical solution of mass
$0<\beta<\tau$ lies in $\mathcal L(P_{\mathrm{spike}})$ by
\cite[Theorem~1.4]{ChengLin00}, so the mass-one potential dominates it
by Proposition~\ref{prop:disk-selector}. Yet for every
fixed positive integer $N$ and every $s\in\R$,
\[
 \sum_n\int_{D_n}|K_N(z)|(1+|z|^2)^s\,dA_0
 \le C_{N,s}\sum_n R_n^{2(N+s)}\rho_n^2
 = C_{N,s}\sum_n R_n^{2(N+s)-2/m_n}<\infty .
\]
Indeed, $m_n\to0$ makes the exponent at most $-1$ eventually,
and $R_n=8^n$. Off these disks the Gaussian bound
$|K_N|\le |K|\le C e^{-|z|^2}$ follows from $\inf U>-\infty$.
Thus $\alpha_1(K_N)=+\infty$ for each $N$. In this example
\[
 \alpha_1(K)=\tau<B_P=1<\alpha_1^*=+\infty .
\]

Even $a=-\infty$ is possible at mass one. In a variant of the
construction, keep $R_n,m_n$ and take $\rho_n=\exp(-m_n^{-2})$.
On $D_n$ the self-contribution is now $-1/m_n+O(m_n)$, while the
other contributions are unchanged up to $O(1)$. Hence
$U\le C+\log R_n-1/m_n$ there, and for every fixed $s\in\R$,
\[
 \int_{D_n}2P(z)(1+|z|^2)^s\,dA_0
 \ge c_s m_nR_n^{2s-2}e^{2/m_n}\longrightarrow\infty .
\]
The bound $U(z)\le\log(1+|z|)$ still gives completeness at mass one.

\subsection{What the two circular means determine}

The classical index tests the arithmetic mean of $P$ on circles,
whereas \eqref{eq:geometric-moment} tests the geometric mean.
We can preserve both means on every circle and still change the
mass interval by spreading the peaks of $P$ over a fixed arc.

\begin{proposition}\label{prop:two-means}
For every $0<\tau<1$ there are smooth positive coefficients $P,P_*$
on $\C$ such that on every circle centered at the origin
\[
 m_P=m_{P_*},\qquad m_{\log P}=m_{\log P_*},
 \qquad\text{yet}\qquad B_P=1,\quad B_{P_*}=\tau .
\]
Both $-2P$ and $-2P_*$ have classical index $\tau$ and infinite
truncated index. The common geometric mean $G$ of $P$ and $P_*$ satisfies
$\int_1^\infty \rho^{1+2s}G(\rho)\,d\rho<\infty$ for every $s\in\R$.
\end{proposition}

\begin{proof}
Take $P=P_{\rm spike}$ from Proposition~\ref{prop:spike-endpoint}
and put $A=m_P$, $G=\exp(m_{\log P})$. All the bumps in the
density $f$ lie in the right half-plane. Since $P=\pi f e^{-2U}$
and $\inf_{\C}U>-\infty$, we have $P\le Ce^{-\rho^2}$ on the
left semicircle. On the right semicircle the mean of $P$ is at
most $2A(\rho)$. Jensen's inequality on the two semicircles gives
$G(\rho)\le(2CA(\rho))^{1/2}e^{-\rho^2/2}$. As
$\alpha_1(-2P)=\tau>0$, we have $\int_1^\infty\rho A(\rho)\,d\rho<\infty$.
The asserted moment bound follows by Cauchy--Schwarz.

We construct $P_*$ with the same two means and with its maximum
on every sufficiently large circle attained throughout the arc
$E=[\pi/2,\pi]$. Put $X=\log(P/G)$, so that $m_X=0$.
For every $\rho>0$ we have $X(-\rho)<X(\ii\rho)$.
Indeed, at both points $f$ has only its Gaussian term, whose
potential is radial. For every $y$ in a bump support,
\[
 |-\rho-y|^2-|\ii\rho-y|^2=2\rho(\operatorname{Re}y+\operatorname{Im}y)>0.
\]
Thus $U(-\rho)>U(\ii\rho)$, proving the claim. In particular,
$A>G$ by strict convexity of the exponential.

Choose a smooth $2\pi$-periodic function $\phi\le1$ with mean zero
and $\phi=1$ on $E$. Let $\chi$ be a smooth radial cutoff with
$0\le\chi\le1$, equal to zero for $\rho\le1$ and to one for
$\rho\ge2$. Put $Y=(1-\chi)X+\chi\phi$. On each circle of positive
radius, $Y$ has mean zero and is nonconstant. For $\chi<1$ this
follows from the strict inequality at the two endpoints of $E$.

Set $P_*=G\exp(\lambda(\rho)Y)$. Its geometric mean is $G$ for
every choice of $\lambda$. To match the arithmetic mean, choose
$\lambda>0$ so that $m_{\exp(\lambda Y)}=A/G$. As a function of
$\lambda$ the left side is strictly convex, has value one and
derivative zero at zero, and tends to infinity since $Y>0$ on an
open arc. The derivative is positive at the unique positive root, so
$\lambda$ depends smoothly on $\rho>0$ by the implicit function theorem. For $0<\rho\le1$ we have
$\lambda=1$, so $P_*=P$ extends smoothly across the origin.
For $\rho\ge2$ the maximum of $P_*$ is attained throughout $E$.
Writing $\delta=|E|/(2\pi)=1/4$, we thus have
\[
 A(\rho)\le P_*(\rho e^{\ii\theta})
 =\max_{|z|=\rho}P_*(z)\le A(\rho)/\delta,\qquad \theta\in E .
\]

Since $m_{P_*}=m_P$, we have $\alpha_1(-2P_*)=\tau$.
To check that the truncated index is infinite for $-2P_*$ as well,
note that the upper bound $A/\delta$ gives $P_*\le Ce^{-\rho^2}$
outside the annuli $|\rho-R_n|<\rho_n$ for $\rho\ge2$.
On these annuli the integral of $\min\{2P_*,(1+\rho^2)^N\}(1+\rho^2)^s$
against $dA_0$ is bounded for every $N\in\mathbb N$ and $s\in\R$ by
$C_{N,s}\sum_n R_n^{2(N+s)+1}\rho_n<\infty$
since $\rho_n=R_n^{-1/m_n}$ and $m_n\to0$.

Finally, let $V\in\mathcal L(P_*)$ have mass $b$ and denote by
$m_E V$ its average over $E$ with respect to $d\theta/(2\pi\delta)$.
By \eqref{eq:mass-log-growth},
\[
 0\le M_V-m_E V\le\delta^{-1}(M_V-m_V)=o(\log\rho).
\]
Hence $m_E V/\log\rho\to b$. For every $s<b$, the lower bound on
$E$ and Jensen's inequality give, for all sufficiently large $\rho$,
\[
 m_{P_*e^{2V}}(\rho)\ge\delta A(\rho)\exp(2m_E V)
                       \ge\delta A(\rho)\rho^{2s}.
\]
Integrating against $\rho\,d\rho$ gives $s\le\alpha_1(-2P_*)=\tau$,
so $b\le\tau$. The classical branch and \eqref{eq:reciprocal-completeness}
give a complete realization of mass $\tau$. Thus $B_{P_*}=\tau$,
whereas $B_P=1$ by Proposition~\ref{prop:spike-endpoint}.
\end{proof}

\needspace{16\baselineskip}
\appendix
\setlength{\abovedisplayskip}{6pt plus 2pt minus 2pt}
\setlength{\belowdisplayskip}{6pt plus 2pt minus 2pt}
\setlength{\belowdisplayshortskip}{4pt plus 2pt minus 2pt}

\section{Radial models and the realization of intrinsic decay}
\label{app:radial-models}

\subsection{Families of realizations of a fixed quartic}

If a positive quartic $Q$ on a noncompact Riemann surface $M$ admits a
complete realization, Lemma~\ref{lem:log-order} gives a biholomorphism
$z\colon M\to\C$. We fix this coordinate throughout, keeping the same
coefficient $P$ in $Q(z,\xi\partial_z)=P(z)|\xi|^4$ for all realizations.

When $P(z)=|z|^{-4+o(1)}$, every complete realization of mass $b<1$
has exponent four by \eqref{eq:power-mass-exponent}. To see how the
leading curvature coefficient depends on $b$, we compute it for the
radial family of Theorem~\ref{thm:full-endpoint}. Varying the Euclidean
power order away from four gives the intervals of exponents in
Corollary~\ref{cor:full-window}.

Put $\rho=|z|$ and $s=\rho^2$. For $P(z)=\mathcal P(s)>0$ we seek
radial realizations with $q_{z\bar z}=e^{v(s)}$. Substituting
$\partial_z\partial_{\bar z}v(s)=v'(s)+sv''(s)=(sv')'$ into
\eqref{eq:conventions} gives
\begin{equation}\label{eq:family-radial}
 Q_q(\partial_z)=-e^v(sv')',\qquad H_q=-e^{-v}(sv')'.
\end{equation}
Thus $q$ realizes the prescribed quartic precisely when
\begin{equation}\label{eq:family-ode}
 (sv')'=-\mathcal P(s)e^{-v}.
\end{equation}
With $U(z)=-v(s)/2$ we recover the plane equation \eqref{eq:fixed-p-plane},
\begin{equation}\label{eq:family-prescribed}
 \Delta_0 U=-2(sv')'=2P(z)e^{2U}.
\end{equation}
We use \eqref{eq:family-prescribed} to obtain a solution at each
interior mass and \eqref{eq:family-ode} to control the error uniformly
as the mass varies.

To vary the logarithmic factors at fixed power order $2\nu>2$, take $\alpha,\beta\in\R$ and set
\begin{equation}\label{eq:family-P}
 \mathcal P(s)=(1+s)^{-\nu}\bigl(\log(e+s)\bigr)^{-\alpha}
                   \bigl(\log\log(e^e+s)\bigr)^{-\beta}.
\end{equation}
The logarithmic factors contribute only $\rho^{o(1)}$. Hence
$P(z)=\rho^{-2\nu+o(1)}$, and the integral test in the proof of
Proposition~\ref{prop:power-coefficient} gives $\alpha_1(-2P)=\nu-1>0$.
Together with the boundedness of $K=-2P$, this implies the
integrability condition of Chen--Ye--Zhou by \cite[Lemma~2.2]{ChenYeZhou20}.

We need the constant term in the expansion of $U_b$ to convert
Euclidean radius to intrinsic distance. For each mass in the interior
of the classical branch,
\begin{equation}\label{eq:family-existence}
 0<b<\nu-1,
\end{equation}
Chen--Ye--Zhou \cite[Theorem~1.1]{ChenYeZhou20} give a unique solution of
\eqref{eq:family-prescribed} satisfying, for some $c_b\in\R$,
\begin{equation}\label{eq:family-U}
 U_b(z)=b\log\rho+c_b+o(1)\qquad(\rho\to\infty).
\end{equation}
Rotating $U_b$ preserves both the equation and the asymptotic expansion.
Thus $U_b$ is radial by uniqueness and smooth by elliptic regularity.
Put
\begin{equation}\label{eq:family-metric}
 v_b(s)=-2U_b(z),\qquad (q_b)_{z\bar z}=e^{v_b(s)},\qquad A_b=e^{-2c_b}.
\end{equation}
Then $e^{v_b(s)}\sim A_b s^{-b}$. We track $A_b$ through the change
of radius to see why it drops out of the leading curvature term
at exponent four.

\begin{proposition}\label{prop:family-geometry}
Fix $\nu>1$ and $\alpha,\beta\in\R$ in \eqref{eq:family-P}.
\begin{enumerate}
\item[(i)] For $0<b<\nu-1$, the metric $q_b$ realizes
$Q(z,\xi\partial_z)=P(z)|\xi|^4$ and has total curvature
\begin{equation}\label{eq:family-mass}
 \int_\C H_{q_b}\,dA_{q_b}=2\pi b .
\end{equation}
It is complete exactly when $b\le1$. If $b_1<b_2$, then
$q_{b_2}<q_{b_1}$ everywhere and $q_{b_1}/q_{b_2}\to\infty$ at infinity.
In particular, distinct members are neither uniformly equivalent nor isometric.

Write $r_b(z)=d_{q_b}(0,z)$. For $b<1$ the intrinsic decay exponent is
$p_{q_b}=4+(2\nu-4)/(1-b)$, and as $s\to\infty$,
\begin{gather}
 r_b\sim B_b s^{(1-b)/2},\qquad B_b=\frac{\sqrt{2A_b}}{1-b},
 \label{eq:family-asymptotics}\\[2pt]
 H_{q_b}r_b^{p_{q_b}}(\log r_b)^\alpha(\log\log r_b)^\beta
 \longrightarrow 2^{2-\alpha}(1-b)^{\alpha-4}B_b^{\,p_{q_b}-4}.
 \label{eq:family-exponent}
\end{gather}
\item[(ii)] On $(0,\nu-1)$, $q_b$ depends continuously on $b$ in
$C^\infty_{\mathrm{loc}}(\C)$, and $A_b$ is continuous in $b$.
The asymptotic $e^{v_b(s)}\sim A_bs^{-b}$ is uniform on compact
subintervals of $(0,\nu-1)$. On each compact interval
$I\subset(0,\min\{1,\nu-1\})$, the limits in
\eqref{eq:family-asymptotics} and \eqref{eq:family-exponent} are
uniform in $b$. Moreover, there are constants $c,C>0$ such that
\begin{equation}\label{eq:family-uniform-bounds}
 c\le H_{q_b}(1+r_b)^{p_{q_b}} \bigl(\log(e+r_b)\bigr)^\alpha \bigl(\log\log(e^e+r_b)\bigr)^\beta\le C
 \qquad (b\in I,\ z\in\C).
\end{equation}
\end{enumerate}
\end{proposition}

\begin{proof}
\prooflead{Mass, order and completeness.}
Equations \eqref{eq:family-radial}--\eqref{eq:family-ode} give
$Q_{q_b}=Q$ and $H_{q_b}=\mathcal P(s)e^{-2v_b(s)}$. The expansion
\eqref{eq:family-U} places $U_b$ in $\mathcal L(P)$. Applying
Lemma~\ref{lem:log-order}, we obtain
\[
 \frac{1}{2\pi}\int_\C H_{q_b}\,dA_{q_b}
 =\frac{1}{2\pi}\int_\C\Delta_0 U_b\,dA_0
 =\lim_{R\to\infty}\frac{m_{U_b}(R)}{\log R}=b.
\]
Thus \eqref{eq:family-mass} holds even for incomplete metrics and excludes
isometries between distinct members.
Proposition~\ref{prop:disk-selector} gives strict increase and
$C^\infty_{\mathrm{loc}}$-continuity of $U_b$ in $b$. Passing to
$q_b=2e^{-2U_b}|dz|^2$ reverses the order and preserves continuity.
For $b_1<b_2$, \eqref{eq:family-U} gives
$q_{b_1}/q_{b_2}\sim(A_{b_1}/A_{b_2})s^{b_2-b_1}\to\infty$.

The radial segment minimizes length. Indeed, on any piecewise smooth
path $\gamma$ from $0$ to $z$, the inequality $|dz|\ge|d\rho|$ gives
\begin{equation}\label{eq:family-distance}
 L_{q_b}(\gamma)\ge \sqrt2\int_\gamma e^{v_b(\rho^2)/2}|d\rho|
 \ge \sqrt2\int_0^{|z|} e^{v_b(t^2)/2}\,dt = r_b(z),
\end{equation}
with equality throughout on the radial segment. The integrand
$\sqrt2 e^{v_b(t^2)/2}\sim\sqrt{2A_b}\,t^{-b}$ gives $r_b\to\infty$
for $b<1$. For $b=1$, which occurs in
\eqref{eq:family-existence} only when $\nu>2$, we have
$r_1\sim\sqrt{2A_1}\log\rho$. In both cases the closed balls about $0$
are compact disks. For $b>1$ a radial ray has finite length.

\prooflead{Uniform control of the metric coefficient.}
The order of the $U_b$ alone does not control the errors in
\eqref{eq:family-U}, as the terms $b\log\rho$ also vary with $b$.
We compare the derivatives of the remainders using the mass outside a disk.

In the variable $s=\rho^2$, the area element is
$dA_{q_b}=2e^{v_b}\rho\,d\rho\,d\theta=e^{v_b}\,ds\,d\theta$.
Thus $H_{q_b}\,dA_{q_b}=F_b(s)\,ds\,d\theta$ with
$F_b(s)=\mathcal P(s)e^{-v_b(s)}$. Integrating
\eqref{eq:family-ode} from zero, where $sv_b'(s)$ vanishes, and
using \eqref{eq:family-mass}, we obtain
\begin{equation}\label{eq:family-mass-ode}
 -sv_b'(s)=\int_0^s F_b(t)\,dt,\qquad
 \int_0^\infty F_b(t)\,dt=b .
\end{equation}
Subtracting the mass inside the disk from the total mass gives
\begin{equation}\label{eq:family-exterior-mass}
 s\frac{d}{ds}\bigl(v_b(s)+b\log s\bigr)
 = b+sv_b'(s)=\int_s^\infty F_b(t)\,dt .
\end{equation}
Fix a compact interval $I\subset(0,\nu-1)$ and set $b_+=\max I$.
Since $U_b\le U_{b_+}$, we have $F_b\le F_{b_+}$ for $b\in I$.
By \eqref{eq:family-U}--\eqref{eq:family-metric},
$v_b(s)+b\log s\to\log A_b$. Dividing \eqref{eq:family-exterior-mass}
by $s$ and integrating from $s>0$ to infinity now gives
\begin{equation}\label{eq:family-uniform-remainder}
 0\le \log A_b-v_b(s)-b\log s
 \le \log A_{b_+}-v_{b_+}(s)-b_+\log s\longrightarrow0 .
\end{equation}
The upper bound involves only the fixed solution of mass $b_+$.
Consequently $\log A_b$ is the uniform limit on $I$ of the continuous
functions $b\mapsto v_b(s)+b\log s$. This proves continuity of $A_b$
and, by exponentiation, the uniform asymptotic for $e^{v_b}$.

\prooflead{Curvature in the intrinsic radius.}
Now fix a compact interval $I\subset(0,\min\{1,\nu-1\})$.
In \eqref{eq:family-distance} the integral up to a fixed $T>1$ is
uniformly bounded. On the tail,
$\sqrt2 e^{v_b(t^2)/2}\sim\sqrt{2A_b}\,t^{-b}$ uniformly on $I$ as
$t\to\infty$. With $b_+=\max I<1$ we have
\[
 \int_T^\rho t^{-b}\,dt
 =\frac{\rho^{1-b}}{1-b}\left[1-(T/\rho)^{1-b}\right],
 \qquad (T/\rho)^{1-b}\le (T/\rho)^{1-b_+}\to0 .
\]
The positive minimum of $A_b$ on $I$ makes the initial integral
negligible uniformly in $b$. This proves \eqref{eq:family-asymptotics}.

The fourth power of the radius cancels the factor $A_b^{-2}$ in
the curvature. Indeed, $B_b^2/A_b=2/(1-b)^2$ gives
\begin{equation}\label{eq:family-fourth-power}
 H_{q_b}r_b^4=s^2\mathcal P(s)\left(\frac{r_b^2}{s e^{v_b(s)}}\right)^2
 =\frac{4s^2\mathcal P(s)}{(1-b)^4}\,(1+o(1)).
\end{equation}
When $\nu=2$, $s^2(1+s)^{-2}\to1$, leaving only the logarithmic factors
in $s^2\mathcal P(s)$.
In general, to cancel the power $s^{2-\nu}$, choose $p$ by
$(p-4)(1-b)/2=\nu-2$. Then
\[
 r_b^{p-4}\sim B_b^{\,p-4}s^{\nu-2},\qquad
 \frac{\log r_b}{\log s}=\frac{1-b}{2}+o(1),\qquad
 \frac{\log\log r_b}{\log\log s}=1+o(1).
\]
These estimates are uniform on $I$ since $p$ is bounded and
$1-b$ stays away from zero. Multiplying \eqref{eq:family-fourth-power}
by $r_b^{p-4}(\log r_b)^\alpha(\log\log r_b)^\beta$ cancels the remaining
powers and logarithms of $s$, leaving
\[
 \frac{4}{(1-b)^4}\left(\frac{1-b}{2}\right)^\alpha B_b^{\,p-4}
 =2^{2-\alpha}(1-b)^{\alpha-4}B_b^{\,p-4}.
\]
Taking logarithms and using $\log\log r_b=o(\log r_b)$ identifies
$p$ with $p_{q_b}$ and proves \eqref{eq:family-exponent}.

The limiting coefficient has a positive minimum and a finite maximum
on $I$. Since $r_b\to\infty$ uniformly there, replacing $r_b$, $\log r_b$
and $\log\log r_b$ by the factors in \eqref{eq:family-uniform-bounds}
changes their product of powers by a factor $1+o(1)$ uniformly in $b$.
This proves the bounds outside a fixed disk. On the disk they follow
from positivity and joint continuity in $(b,z)$.
\end{proof}

At $\nu=2$, the factor $B_b^{\,p_{q_b}-4}$ in
\eqref{eq:family-exponent} is one. If also $\alpha=4$, the remaining
coefficient $2^{2-\alpha}(1-b)^{\alpha-4}$ equals $1/4$ for every
$0<b<1$, as in Theorem~\ref{thm:full-endpoint}.
For $\nu\ne2$ we can choose the mass to prescribe the exponent and use
\eqref{eq:family-uniform-bounds} to keep the constants uniform.

\Needspace{11\baselineskip}
\begin{corollary}[An interval of exponents for one quartic]\label{cor:full-window}
For every nondegenerate compact interval $J$ contained in $(2,4)$ or
$(4,\infty)$, a single positive quartic on $\C$ admits a
$C^\infty_{\mathrm{loc}}$-continuous family of complete realizations
$\{h_t:t\in J\}$ satisfying
\begin{equation}\label{eq:window-family}
 c(1+r_{h_t})^{-t}\le H_{h_t}\le C(1+r_{h_t})^{-t}
 \qquad (t\in J)
\end{equation}
with $c,C>0$ independent of $t$. For $t_1<t_2$ in $J$, we have
$h_{t_1}<h_{t_2}$ everywhere if $J\subset(2,4)$ and
$h_{t_1}>h_{t_2}$ everywhere if $J\subset(4,\infty)$. The ratio of
the larger metric to the smaller tends to infinity as $|z|\to\infty$,
and the metrics are nonisometric.
\end{corollary}

\begin{proof}
Take $P(z)=(1+|z|^2)^{-\nu}$. As $b$ increases through $(0,\min\{1,\nu-1\})$, the exponent
$p_{q_b}=4+(2\nu-4)/(1-b)$ in Proposition~\ref{prop:family-geometry}(i)
decreases from $2\nu$ to $2$ for $1<\nu<2$ and increases from $2\nu$
to infinity for $\nu>2$. For $J=[t_-,t_+]$, choose $t_+<2\nu<4$ if
$t_+<4$, or $4<2\nu<t_-$ if $t_->4$. Solving $p_{q_b}=t$ gives
\[
 b(t)=\frac{t-2\nu}{t-4},\qquad h_t=q_{b(t)} .
\]
The compact interval $b(J)$ lies in $(0,\min\{1,\nu-1\})$, where
part~(ii) with $\alpha=\beta=0$ gives continuity and the uniform
bounds \eqref{eq:window-family}. Our choice of $\nu$ makes
$b'(t)=(2\nu-4)/(t-4)^2$ negative on $J\subset(2,4)$ and positive
on $J\subset(4,\infty)$.
The order now follows from the strict decrease of $q_b$ with $b$.
Part~(i) also shows that the ratio diverges and the total curvatures
$2\pi b(t)$ are distinct.
\end{proof}

%In particular, fix $2\le\ell<u<\infty$ and choose a nondegenerate
%compact interval $J\subset(\ell,u)$ on one side of four. For $t\in J$,
%\eqref{eq:window-family} gives
%$c(1+r_{h_t})^{-u}\le H_{h_t}\le C(1+r_{h_t})^{-\ell}$.
%For $\ell=2$ one can fix a single quartic for all $u>2$ by taking
%$\nu=3/2$ and choosing $J\subset(2,\min\{3,u\})$. For $2<u<3$
%this answers the positive-quartic part of the first question
%at the end of \cite{Companion}.

\needspace{7\baselineskip}
\begin{example}\label{ex:radial-one-complete}
For $p>4$, Theorem~\ref{thm:actual-comparison} requires both metrics
to be complete, even under the stronger bounds \eqref{eq:pure-bounds}.
To see this, take $2<\nu<p/2$ and $P(z)=(1+|z|^2)^{-\nu}$.
For $g$ choose the mass giving exponent $p$ as above. For $h$ we
seek a mass greater than one. In this range \eqref{eq:family-distance}
gives a bounded radius, and \eqref{eq:pure-bounds} then requires
$H_h\asymp1$. The asymptotic
$H_{q_b}=(1+s)^{-\nu}e^{-2v_b(s)}\sim A_b^{-2}s^{2b-\nu}$
forces $2b_h=\nu$. We therefore take
\begin{equation}\label{eq:radial-incomplete-parameters}
 b_g=\frac{p-2\nu}{p-4},\qquad b_h=\frac{\nu}{2},
 \qquad 0<b_g<1<b_h<\nu-1.
\end{equation}
By Proposition~\ref{prop:family-geometry}, $g=q_{b_g}$ is complete with
$H_g\asymp(1+r_g)^{-p}$, while $h=q_{b_h}$ is incomplete with
$H_h\to A_{b_h}^{-2}>0$. Hence $H_h\asymp1\asymp(1+r_h)^{-t}$ for
every $t>0$. These bounds impose no decay at infinity on $H_h$.
Taking $t=p$ gives \eqref{eq:pure-bounds} for both metrics, yet
$Q_g=Q_h$ and $g/h\to\infty$.
\end{example}

%\Needspace{19\baselineskip}
\medskip
\noindent\prooflead{The critical family at mass one.}
For $\nu=2$ the range \eqref{eq:family-existence} stops just short
of mass one. In the variable $t=\log\rho$ the radial length element is
$\sqrt2\,e^{t-U_b(e^t)}\,dt$. At $b=1$ the linear term in $U_b(e^t)$
cancels $t$, so the remainder determines the intrinsic radius.

\begin{proposition}\label{prop:radial-endpoint}
Let $P(z)=\mathcal P(|z|^2)$ be given by \eqref{eq:family-P} with
$\nu=2$ and $\alpha,\beta\in\R$. Its complete realization $q_1$
of mass one satisfies $p_{q_1}=\max\{2,\alpha\}$. More precisely,
put $r=d_{q_1}(0,z)$ and $\mu=1-\alpha/2$. As $r\to\infty$,
\[
 H_{q_1}\sim
 \begin{cases}
 \displaystyle\frac{\mu}{(1+\mu)^2r^2}, & \alpha<2,\\[5pt]
 \displaystyle\frac{1}{2r^2\log r}(1-\beta), & \alpha=2,\ \beta<1,\\[5pt]
 \displaystyle\frac{1}{2r^2\log r\log\log r}, & \alpha=2,\ \beta=1,\\[5pt]
 C_{\alpha,\beta}\,r^{-\alpha}(\log r)^{-\beta},
    & \alpha>2\ \text{or}\ (\alpha=2,\ \beta>1),
 \end{cases}
\]
where $C_{\alpha,\beta}>0$ and $C_{4,\beta}=1/4$ for every $\beta$.
\end{proposition}

\begin{proof}
Since $P=\rho^{-4+o(1)}$, Proposition~\ref{prop:power-coefficient}
and Theorem~\ref{thm:realization} give existence and uniqueness at
mass one. By rotation invariance the potential $U$ is radial.
Write $r$ as a function of $t=\log\rho$ and set
$u(t)=U(e^t)-t$, $D(t)=2e^{4t}P(e^t)$. Then
\[
 D(t)\sim D_0(t):=2^{1-\alpha}t^{-\alpha}(\log t)^{-\beta},
 \qquad
 u''=D e^{2u},\quad r'=\sqrt2\,e^{-u},\quad H_{q_1}=\tfrac12 D e^{4u}.
\]
Indeed, \eqref{eq:fixed-p-plane} gives
$1+u'=\rho U_\rho=(2\pi)^{-1}\int_{|z|<\rho}\Delta_0 U\,dA_0
\uparrow 1$, and radial segments minimize length.
Thus $u$ decreases and $-u'(t)=\int_t^\infty D(s)e^{2u(s)}\,ds$.

If $\int_2^\infty sD_0(s)\,ds<\infty$, integrating this last identity
once more and using the upper bound on $u$ gives $u\to L\in\R$.
This occurs for $\alpha>2$ or for $\alpha=2$, $\beta>1$.
Now $r\sim\sqrt2\,e^{-L}t$. Substituting in the curvature formula gives
$C_{\alpha,\beta}=2^{-\alpha/2}e^{(4-\alpha)L}$.

Suppose the integral diverges. With $x=\log t$ the equation reads
$u_{xx}-u_x=t^2D e^{2u}$. Balancing $-u_x$ against the right side
suggests $(e^{-2u})_x\sim2t^2D_0$, so we try
\[
 \Phi(t)=2\int_2^t sD_0(s)\,ds,\qquad Z(t)=-\tfrac12\log\Phi(t).
\]
Write $\kappa(t)=-tZ'(t)=t^2D_0(t)/\Phi(t)$.
Since $\Phi\to\infty$, integrating
$(t^2D_0)'=(2-\alpha-\beta/\log t)\Phi'/2$ gives $\kappa\to\mu$.
In particular $Z'\to0$, and direct differentiation yields
\[
 \frac{Z''}{D_0 e^{2Z}}
 =\alpha-1+\frac{\beta}{\log t}+2\kappa\longrightarrow1 .
\]

To justify the balance, put $w=u-Z$. Then $w'\to0$ and
$w''=Z''((1+o(1))e^{2w}-1)$. Given $\varepsilon>0$, for either
sign $\sigma=\pm1$ there are $T$ and $\delta>0$ such that
$\sigma w''\ge\delta Z''>0$ wherever $t>T$ and $\sigma w>\varepsilon$.
Convexity excludes a component of this set with both endpoints in
$(T,\infty)$. On an unbounded component, integration to infinity
gives $\sigma w'\le\delta Z'$. Integrating again contradicts
$\sigma w>\varepsilon$ since $Z\to-\infty$. Only a bounded component
abutting $T$ can remain for each sign. Hence $u=Z+o(1)$.

As $(t\sqrt\Phi)'=(1+\kappa)\sqrt\Phi$, the radial length and curvature satisfy
\[
 r\sim\frac{\sqrt2\,t\sqrt\Phi}{1+\mu},
 \qquad H_{q_1}r^2\sim\frac{\kappa(t)}{(1+\mu)^2}.
\]
For $\alpha<2$ we have $\mu>0$. For $\alpha=2$,
$\Phi(t)=\int_{\log 2}^{\log t}v^{-\beta}\,dv$ and $\log r\sim\log t$.
Thus $\kappa\sim(1-\beta)/(2\log t)$ if $\beta<1$, while
$\kappa\sim1/(2\log t\log\log t)$ if $\beta=1$.
These give the remaining cases.
\end{proof}

\Needspace{10\baselineskip}
\subsection{Complete metrics with prescribed intrinsic decay}\label{app:models}

So far we have fixed the quartic and computed the intrinsic decay.
To prescribe the decay directly, it is convenient to work in the
intrinsic radius. The same construction will allow the lower and
upper exponents in Theorem~\ref{thm:oscillatory-comparison} to differ.

Let $k$ be smooth, positive and even on $\R$, with
$\sup_{r\ge0}r^2k(r)<\infty$. We seek $H_q\asymp k$ for a metric
$ds_q^2=dr^2+\psi(r)^2d\theta^2$ with $\psi(0)=0$ and $\psi'(0)=1$.
Writing $F=\psi'$ gives $H_q=-F'/\psi$. We therefore seek
$-F'\asymp k\psi$. Replacing $\psi(r)=\int_0^r F(t)\,dt$
by $rF(r)$ leads to the first-order equation $-F'=crkF$.
To justify this substitution, we must compare $F(r)$ with its average
on $[0,r]$. Choose $c>0$ with $\sigma=c\sup_{r\ge0}r^2k(r)<1$ and put
\begin{equation}\label{eq:model-F}
 F(r)=\exp\!\left(-c\int_0^r t k(t)\,dt\right),\qquad
 \psi(r)=\int_0^r F(t)\,dt .
\end{equation}
Integrating the identity $(rF)'=(1-cr^2k)F$ from $0$ to $r$ gives
\[
 (1-\sigma)\psi(r)\le rF(r)\le\psi(r),\qquad
 c(1-\sigma)k(r)\le H_q(r)=ck(r)\frac{rF(r)}{\psi(r)}\le ck(r).
\]
The smooth even function $F$ has $F(0)=1$. Its integral $\psi$ is
smooth and odd with $\psi'(0)=1$, giving a smooth metric at the
origin with $H_q(0)=ck(0)$. The inequality $ds_q\ge|dr|$, with
equality on radial segments, identifies $r$ as the distance from
the origin. The closed balls about the origin are compact disks,
which proves completeness.

Equip the oriented plane with the complex structure induced by $q$.
By Lemma~\ref{lem:log-order} it is conformally $\C$, and the mass is
$b_q=\int_0^\infty -F'(r)\,dr=1-F(\infty)$.
For any finite $p\ge2$ and $\alpha\ge0$, taking
$k(r)=(1+r^2)^{-p/2}(\log(e+r^2))^{-\alpha}$ gives
$H_q\asymp(1+r_q)^{-p}(\log(e+r_q))^{-\alpha}$ and hence $p_q=p$.

Let $\chi$ be a smooth even $2\pi$-periodic function with
$0\le\chi\le1$, zero near $0$ and one near $\pi$.
Take $k(r)=e^{-r^2\chi(r)}/(1+r^2)$ in \eqref{eq:model-F}.
The intervals of fixed width about $2n\pi$ on which $\chi=0$
contribute at least $C/n$ each to $\int_0^\infty rk(r)\,dr$.
Hence $F(\infty)=0$ and $b_q=1$. Since $H_q\asymp k$,
the curvature is bounded and the quotient in \eqref{eq:actual-exponent}
tends to two along $r=2n\pi$ and to infinity along $r=(2n+1)\pi$.
The bound $H_q\le c/(1+r^2)$ gives $p_q^-\ge2$, so
$p_q^-=2$ and $p_q^+=+\infty$.

\medskip
\noindent\prooflead{Acknowledgements.}
I am deeply grateful to Professor Ren Xin-An for his continued encouragement and support over the years. The questions studied in this paper grew out of conversations with Professor Lei Ni. I thank him for encouraging me to look beyond the applications of the Schwarz lemma that we discussed and to explore further rigidity questions concerning how curvature determines the metric.

\medskip
\noindent\prooflead{Use of AI.}During the preparation of this work, the author used AI tools, particularly ChatGPT, to explore proof strategies, assist with asymptotic calculations, and refine the presentation. The author verified and revised all AI-generated suggestions incorporated into the paper and takes full responsibility for its mathematical content, references, and final text.

\begingroup
\fontsize{9.5}{11.15}\selectfont

\endgroup

\bigskip
\begingroup
\footnotesize
\raggedright
\setlength{\parindent}{0pt}
\setlength{\parskip}{0pt}

\Needspace{3\baselineskip}
\textsc{Xu Pang, School of Mathematical Sciences,
Guizhou Normal University, Guiyang 550025, China}\par
\nobreak
\textit{Email address:} \texttt{2531528680@qq.com}\par
%\href{mailto:name@example.com}{\nolinkurl{2531528680@qq.com}}\par

\endgroup
\end{document}